\documentclass[10pt]{amsart}%
\usepackage{amssymb}
\usepackage{amsfonts}
\usepackage{geometry}%
\usepackage{amsmath}%
\usepackage{graphicx}

\usepackage{tikz}
\usetikzlibrary{arrows.meta}
\providecommand{\U}[1]{\protect\rule{.1in}{.1in}}
\newtheorem{theorem}{Theorem}
\theoremstyle{plain}
\newtheorem{maintheorem}{Theorem}

\newtheorem{lemma}[theorem]{Lemma}
\newtheorem{notation}[theorem]{Notation}

\newtheorem{remark}[theorem]{Remark}

\newtheorem{summary}[theorem]{Summary}
\numberwithin{equation}{section}
\usepackage{booktabs}
\usepackage{url}
\allowdisplaybreaks[2]
\newcommand{\R}{\mathbb R}

\newcommand{\F}{\mathcal F}
\newcommand{\cV}{\mathcal V}
\newcommand{\ind}{\mathbf 1}
\newcommand{\dd}{\,\mathrm d}
\newcommand{\norm}[1]{\left\lVert #1\right\rVert}

\newcommand{\ip}[2]{\left\langle #1,#2\right\rangle}
\DeclareMathOperator{\sgn}{sgn}
\title[Mixed-norm estimates for fractional integrals]{Mixed-Norm Estimates for Product Fractional Integrals and Hyperbolic Riesz Potentials}
\date{}
\begin{document}
\author[E.T. Sawyer]{Eric T. Sawyer}
\address{Department of Mathematics \& Statistics, McMaster University, 1280 Main Street
West, Hamilton, Ontario, Canada L8S 4K1 }
\email{sawyer@mcmaster.ca}
\author[Z. Shuang]{Zhen Shuang}
\address{Department of Mathematics \& Statistics, McMaster University, 1280 Main Street
West, Hamilton, Ontario, Canada L8S 4K1}
\email{shuangz@mcmaster.ca}
\thanks{\textit{Research supported in part by NSERC}}

\begin{abstract}
We study the boundedness of the product fractional integral
$I_{\alpha,\beta}^{n,m}$ between mixed Lebesgue spaces on
$\mathbb R^n\times\mathbb R^m$. We treat both orders of integration and,
in the plane, characterize boundedness for every orientation of the
coordinate axes and determine the size of the operator norm as a function of the angle. A rotation through $\pi/4$ transforms the kernel
$|t^2-u^2|^{\alpha-1}$ into a constant multiple of a product kernel,
yielding mixed-norm estimates for the (extended) hyperbolic Riesz potential
$\mathcal H_\alpha$ on the whole plane.

In higher dimensions, we consider the hyperbolic Riesz potential
$\widetilde I_\alpha$, whose kernel is supported on the forward light cone
in $\mathbb R^n\times\mathbb R$, with $n\geq2$. We characterize boundedness from
$L_x^{p_1}L_y^{p_2}$ to $L_x^{q_1}L_y^{q_2}$, with the norm in the time
variable $y$ taken before the norm in the spatial variable $x$, for
$\frac{n-1}2<\alpha<\frac{n+1}2$ when $n\ge3$ and for $\frac34\le\alpha<\frac32$ when $n=2$.
For the analytic continuation of the normalized kernel to $\frac12\le\alpha<\frac{n+1}2$ we prove bounds when $p_2\le2\le q_2$;
these include estimates for the inhomogeneous wave equation in every dimension $n\ge2$.
The proof combines a partial Fourier transform in time with estimates for
oscillatory convolutions in space and an interpolation argument.
\end{abstract}
\maketitle
\setcounter{tocdepth}{1}
{\small\tableofcontents\par}
\newpage

\section{Introduction}

\subsection{Background}

The classical fractional integral $I_\sigma$ on $\R^d$, $0<\sigma<d$, is convolution with $|z|^{\sigma-d}$. Its kernel is singular only at the origin, and the Hardy--Littlewood--Sobolev theorem, which goes back to \cite{HardyLittlewood} in one dimension, says that for $1<p,q<\infty$ it maps $L^p(\R^d)$ to $L^q(\R^d)$ exactly when $1/p-1/q=\sigma/d$. Homogeneity alone decides the matter. In this paper we study fractional integrals whose kernels are singular on larger sets, for which homogeneity is no longer enough, and we measure them in mixed norms, which see the position of the singular set relative to the coordinate axes. Two singular sets are considered: the union of the coordinate subspaces
\[
 \{(u,t)\in\R^n\times\R^m:\ |u|\,|t|=0\},
\]
and the light cone $\{(u,t)\in\R^n\times\R:\ t=|u|\}$.

\begin{figure}[htbp]
    \centering
    \begin{tikzpicture}[>=Stealth, line cap=round, line join=round]
        % Insert the cone drawing commands here.
  % A horizontal section is drawn in perspective as an ellipse.
  \coordinate (O) at (0,0);
  \coordinate (L) at (-1.99,2.97);
  \coordinate (R) at ( 1.99,2.97);

  \fill[blue!9] (O) -- (L)
    arc[start angle=186,end angle=354,x radius=2cm,y radius=.32cm]
    -- cycle;
  \draw[->] (O) -- ( 2.55,-.52) node[right] {$u_1$};
  \draw[->] (O) -- (-2.55,-.52) node[left]  {$u_2$};
  \draw[->] (O) -- (0,3.85) node[above] {$t$};

  \draw[blue!65!black,thick] (L) -- (O) -- (R);
  \draw[blue!65!black,thick,dashed] (R)
    arc[start angle=-6,end angle=186,x radius=2cm,y radius=.32cm];
  \draw[blue!65!black,thick] (L)
    arc[start angle=186,end angle=354,x radius=2cm,y radius=.32cm];

  \node at (.52,2.0) {$t>|u|$};
  \draw[<-] (1.38,2.06) -- (2.06,2.06)
    node[right] {$t=|u|$};
  \fill (O) circle (1.2pt) node[below=3pt] {$0$};
    \end{tikzpicture}
    \caption{Forward light cone in $\mathbb{R}^3$.}
    \label{fig:forward-light-cone}
\end{figure}
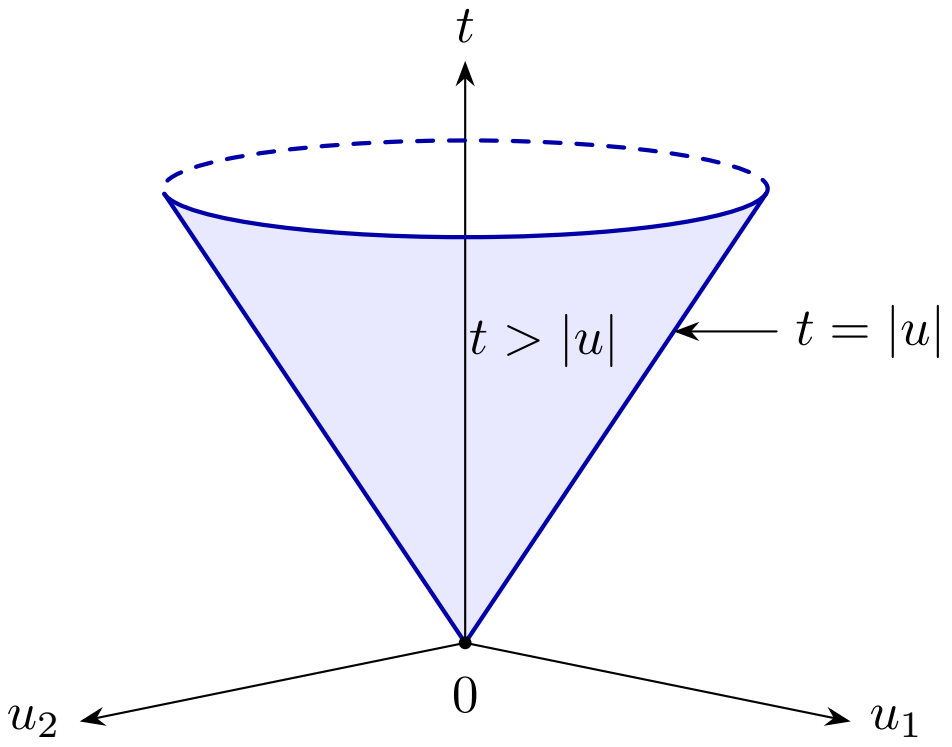

The first is the singular set of the \emph{product fractional integral}
\begin{equation}\label{intro:product}
 I^{n,m}_{\alpha,\beta}f(x,y)
 =\int_{\R^n\times\R^m}|u|^{\alpha-n}|t|^{\beta-m}f(x-u,y-t)\dd u\dd t,
 \qquad 0<\alpha<n,\ 0<\beta<m,
\end{equation}
whose weighted theory was studied in \cite{SaWa}. The second is the singular set of the \emph{hyperbolic Riesz potential}
\begin{equation}\label{intro:hyperbolic}
 \widetilde I_\alpha f(x,y)
 =\int_{\{t>|u|\}}\left(t^2-|u|^2\right)^{\alpha-\frac{n+1}{2}}f(x-u,y-t)\dd u\dd t,
\end{equation}
whose kernel is locally integrable when $\alpha>(n-1)/2$ (Figure~\ref{fig:forward-light-cone}). These potentials were introduced by M.~Riesz \cite{Riesz1949} in his treatment of the Cauchy problem. In the normalization \eqref{intro:hyperbolic},
\begin{equation}\label{intro:box}
 \widetilde I_\alpha=c_{n,\alpha}\,\Box^{-\alpha},\qquad
 \Box=\partial_y^2-\Delta_x,\qquad
 c_{n,\alpha}=2^{2\alpha-1}\pi^{\frac{n-1}{2}}\,\Gamma(\alpha)\,\Gamma\!\left(\alpha-\tfrac{n-1}{2}\right),
\end{equation}
where $\Box^{-\alpha}$ is the forward (retarded) fractional power of the wave operator. Thus $y$ plays the role of time. For $n=2$ and $\alpha=1$, the function $v=(2\pi)^{-1}\widetilde I_1F$ is the solution of $\Box v=F$ that vanishes in the distant past, for $F$ smooth with compact support.

For the unmixed estimate $\widetilde I_\alpha:L^p(\R^{n+1})\to L^q(\R^{n+1})$, homogeneity requires $1/p-1/q=2\alpha/(n+1)$, and the singularity along the cone imposes two further strict inequalities. The sharp range for $\frac12\le\alpha<\frac{n+1}{2}$ is due to Oberlin \cite{Oberlin1989}; we recall it in Theorem~\ref{thm:oberlin-alpha}. For the wave equation itself see also Strichartz \cite{Strichartz1977} and Harmse \cite{Harmse}. Smaller orders are considered in \cite{Lee2003,ChoKimLeeShim}, and a recent preprint of Wang \cite{Wang} announces the sharp result for the remaining orders.

\subsection{Mixed norms and the order of integration}

Mixed-norm Lebesgue spaces were introduced by Benedek and Panzone \cite{BenedekPanzone}. For $f$ on $\R^n\times\R^m$ we write
\[
 \norm{f}_{L_x^{p_1}L_y^{p_2}}
 =\left[\int_{\R^n}\left(\int_{\R^m}|f(x,y)|^{p_2}\dd y\right)^{p_1/p_2}\dd x\right]^{1/p_1},
\]
so that the $y$-norm is taken first. Throughout, $1<p_j,q_j<\infty$ and
\[
 \delta_j=\frac1{p_j}-\frac1{q_j},\qquad j=1,2.
\]
We call $\delta_1$ and $\delta_2$ the \emph{gains} in $x$ and in $y$. For translation-invariant operators the gains are nonnegative, as in the classical theorem of H\"ormander \cite{Hormander}. The question is how the total gain fixed by homogeneity may be divided between the two groups of variables.

For the isotropic Riesz potential the division is essentially free. Its mixed-norm estimates were studied by Adams and Bagby \cite{DAdBa}, and Chen and Sun \cite{TCheSn} characterized all admissible exponents. In the case relevant here, the Riesz potential of order $2\alpha$ on $\R^n\times\R$ is bounded from $L_x^{p_1}L_y^{p_2}$ to $L_x^{q_1}L_y^{q_2}$, when $\delta_1>0$, if and only if $n\delta_1+\delta_2=2\alpha$ and $\delta_2\ge0$. For kernels with larger singular sets the division is constrained, and the constraint reflects the geometry of the set. The results below make this precise.

For the wave equation, mixed norms are usually taken in the order $L^q_tL^r_x$, with space first. This is the setting of the Strichartz estimates; see \cite{Strichartz1977,GinibreVelo,KeelTao} and, for the inhomogeneous problem, \cite{Foschi,Taggart}. The norm $L_x^{q_1}L_y^{q_2}$ used here for $\widetilde I_\alpha$ takes time first. Estimates of this kind are known as \emph{reversed} Strichartz estimates. Beceanu and Goldberg \cite{BeceanuGoldberg} proved such estimates for the wave equation in $\R^3$, including equations with a potential; see also B\"orjeson \cite{Borjeson1988} for mixed-norm estimates of the related means over balls and spheres. Since time comes first, one can take the Fourier transform in time and treat the spatial operators one time frequency at a time. Our argument rests on this.

\subsection{Results in the plane}

When the norms are taken along the coordinate directions of \eqref{intro:product}, there is no freedom at all: $I^{n,m}_{\alpha,\beta}$ is bounded from $L_x^{p_1}L_y^{p_2}$ to $L_x^{q_1}L_y^{q_2}$ if and only if $\delta_1=\alpha/n$ and $\delta_2=\beta/m$ (Theorem~\ref{prd mix no wgh}). The kernel is homogeneous in each group of variables separately, and each order must be matched by its own gain.

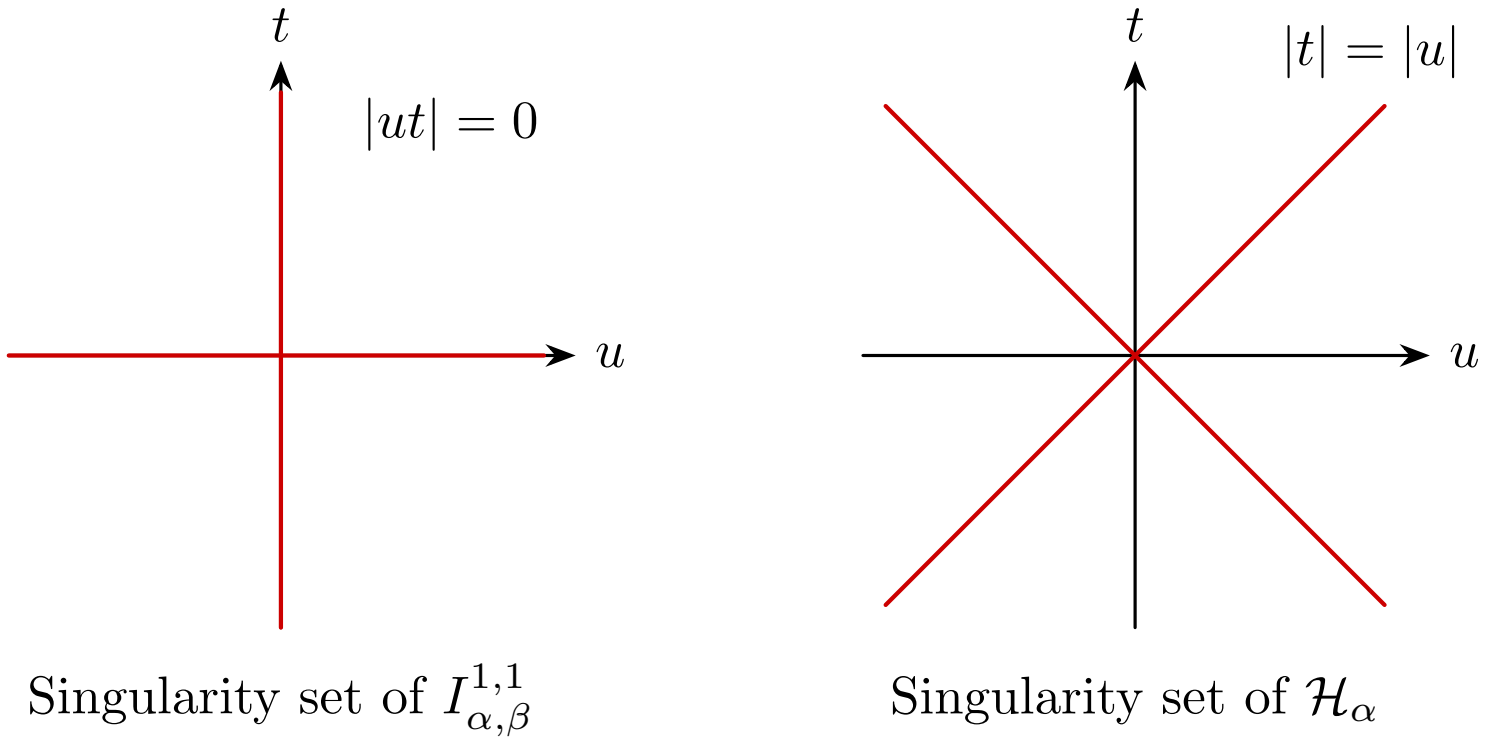
\begin{figure}[htbp]
    \centering
    \begin{tikzpicture}[
        axis/.style={-{Stealth[length=2mm]}, black, semithick},
        locus/.style={red!80!black, thick},
        line cap=round
    ]

    % Left panel: |ut| = 0, the union of the coordinate axes.
    \begin{scope}
        \draw[axis] (-1.8,0) -- (1.95,0) node[right] {$u$};
        \draw[axis] (0,-1.8) -- (0,1.95) node[above] {$t$};

        % Highlight the axes while keeping the arrowheads black.
        \draw[locus] (-1.8,0) -- (1.74,0);
        \draw[locus] (0,-1.8) -- (0,1.74);

        \node at (1.12,1.53) {$|ut|=0$};
        \node at (0,-2.28)
            {Singularity set of $I_{\alpha,\beta}^{1,1}$};
    \end{scope}

    % Right panel: |t| = |u|, the union of the lines t=u and t=-u.
    \begin{scope}[xshift=5.65cm]
        \draw[axis] (-1.8,0) -- (1.95,0) node[right] {$u$};
        \draw[axis] (0,-1.8) -- (0,1.95) node[above] {$t$};

        \draw[locus] (-1.65,-1.65) -- (1.65, 1.65);
        \draw[locus] (-1.65, 1.65) -- (1.65,-1.65);

        \node[above] at (1.56,1.71) {$|t|=|u|$};
        \node at (0,-2.28)
            {Singularity set of $\mathcal H_{\alpha}$};
    \end{scope}

    \end{tikzpicture}
    \caption{Singularity sets in the $(u,t)$-plane.
    The sets are shown in red.}
    \label{fig:singularity-sets}
\end{figure}

Rotating the axes destroys this separate homogeneity. Let $n=m=1$, let $R_\theta$ be the counterclockwise rotation through $\theta$, and let $R_\theta(L_x^{p_1}L_y^{p_2})$ be the mixed-norm space whose axes have been rotated through $\theta$. We also consider the extension of the hyperbolic potential to the whole plane,
\[
 \mathcal H_\alpha f(x,y)=\int_{\R^2}|t^2-u^2|^{\alpha-1}f(x-u,y-t)\dd u\dd t,\qquad 0<\alpha<1,
\]
whose singular set is the image of the coordinate axes under $R_{\pi/4}$ (Figure~\ref{fig:singularity-sets}).

\begin{maintheorem}\label{intro:A}
Let $1<p_j,q_j<\infty$ for $j=1,2$, and let $0<\alpha,\beta<1$.
\begin{enumerate}
\item If $\theta$ is not an integer multiple of $\pi/2$, then $I^{1,1}_{\alpha,\beta}$ is bounded from $R_\theta(L_x^{p_1}L_y^{p_2})$ to $R_\theta(L_x^{q_1}L_y^{q_2})$ if and only if
\[
 \delta_1+\delta_2=\alpha+\beta\qquad\text{and}\qquad 0\le\delta_2\le\min\{\alpha,\beta\}.
\]
\item $\mathcal H_\alpha$ is bounded from $L_x^{p_1}L_y^{p_2}$ to $L_x^{q_1}L_y^{q_2}$ if and only if
\[
 \delta_1+\delta_2=2\alpha\qquad\text{and}\qquad 0\le\delta_2\le\delta_1.
\]
The same conditions characterize boundedness from $L_y^{p_1}L_x^{p_2}$ to $L_y^{q_1}L_x^{q_2}$.
\end{enumerate}
\end{maintheorem}

Part (1) is Theorem~\ref{main thm rtt in 2} together with Remark~\ref{theta [0,pi/2)]}, and part (2) is Theorem~\ref{thm:HRP_mx}. The set of admissible gains is a single point when the axes are aligned with the singular set and a segment at every other angle. The conditions on the exponents do not otherwise depend on the angle; only the operator norm does, and we determine how: for $0<\theta<\pi/2$ it is comparable to $(\sin\theta)^{\alpha-\delta_1}(\cos\theta)^{\beta-\delta_1}$, uniformly in $\theta$. In part (2), the inner gain never exceeds the outer gain, whichever variable is integrated first.

\subsection{Results in higher dimensions}

For $n\ge2$ no rotation turns the cone into a product set, and a new phenomenon appears. Our main result is the following.

\begin{maintheorem}\label{intro:B}
Let $n\ge2$ and $1<p_j,q_j<\infty$ for $j=1,2$. Suppose that $\frac{n-1}{2}<\alpha<\frac{n+1}{2}$ and, if $n=2$, that $\alpha\ge\frac34$. Then $\widetilde I_\alpha$ is bounded from $L_x^{p_1}L_y^{p_2}(\R^{n+1})$ to $L_x^{q_1}L_y^{q_2}(\R^{n+1})$ if and only if
\begin{equation}\label{intro:N}
 n\delta_1+\delta_2=2\alpha,\qquad 0\le\delta_2\le\delta_1,\qquad
 \frac{n}{p_1'}<\frac{n+1-2\alpha}{2},\qquad
 \frac{n}{q_1}<\frac{n+1-2\alpha}{2}.
\end{equation}
\end{maintheorem}

This is Theorem~\ref{thm:main}. We comment on the four conditions.

\begin{enumerate}
\item The identity $n\delta_1+\delta_2=2\alpha$ is homogeneity, and $\delta_2\ge0$ comes from translation invariance.
\item The condition $\delta_2\le\delta_1$ is not present for the isotropic Riesz potential of the same order. It is a Knapp-type condition, detected by thin sets lying along a light ray, on which the kernel is large. At $\delta_1=\delta_2$ the gains are those of the unmixed estimate, so \eqref{intro:N} says that one may move gain from time to space, but not in the opposite direction.
\item The two strict inequalities restrict only the \emph{outer} exponents $p_1$ and $q_1$. They express the decay of the kernel at spatial infinity, and they force $p_1<2<q_1$. When $p_1=p_2$ and $q_1=q_2$, \eqref{intro:N} reduces to Oberlin's conditions.
\item If $n=1$ is put into \eqref{intro:N}, the strict inequalities follow from the others, since $1/p_1'+1/q_1=1-\delta_1\le1-\alpha$. What remains is exactly the condition in part (2) of Theorem~\ref{intro:A}. For $n\ge2$ they are independent conditions.
\end{enumerate}

The case $n=2$, $\alpha=1$ is covered by Theorem~\ref{intro:B} and concerns the wave equation. If $v$ is the forward solution of $\Box v=F$ in $\R^{2+1}$, then, for $1<p_j,q_j<\infty$,
\[
 \norm{v}_{L_x^{q_1}L_t^{q_2}(\R^{2+1})}\lesssim\norm{F}_{L_x^{p_1}L_t^{p_2}(\R^{2+1})}
\]
if and only if
\[
 2\delta_1+\delta_2=2,\qquad 0\le\delta_2\le\delta_1,\qquad p_1<\tfrac43,\qquad q_1>4.
\]

The condition on $\alpha$ when $n=2$ is used only for sufficiency. If $n=2$ and $\frac12<\alpha<\frac34$, then \eqref{intro:N} is still necessary, and it is sufficient when either $p_2\le2\le q_2$ or $\delta_2\le\alpha-\frac12$, by Theorems~\ref{thm:sufficiency_1} and~\ref{thm:sufficiency_2}. We do not know whether it is sufficient in general.

For $\alpha\le\frac{n-1}2$ the kernel in \eqref{intro:hyperbolic} is not locally integrable, but the normalized kernel
\[
 K_\alpha=\Gamma\!\left(\alpha-\tfrac{n-1}2\right)^{-1}\left(t^2-|u|^2\right)^{\alpha-\frac{n+1}2}\ind_{\{t>|u|\}}
\]
continues analytically in $\alpha$ as a distribution. For time exponents on opposite sides of $2$ we obtain estimates in the full range of orders in Oberlin's theorem.

\begin{maintheorem}\label{intro:C}
Let $n\ge2$, $\frac12\le\alpha<\frac{n+1}2$ and $1<p_j,q_j<\infty$ for $j=1,2$. If \eqref{intro:N} holds and $p_2\le2\le q_2$, then convolution with $K_\alpha$ is bounded from $L_x^{p_1}L_y^{p_2}(\R^{n+1})$ to $L_x^{q_1}L_y^{q_2}(\R^{n+1})$.

In particular, let $n\ge2$ and let $v$ be the forward solution of $\Box v=F$ in $\R^{n+1}$, $F\in C_c^\infty(\R^{n+1})$. If $p_2\le2\le q_2$ and
\[
 n\delta_1+\delta_2=2,\qquad0\le\delta_2\le\delta_1,\qquad
 \frac n{p_1'}<\frac{n-1}2,\qquad\frac n{q_1}<\frac{n-1}2,
\]
then
\[
 \norm{v}_{L_x^{q_1}L_t^{q_2}(\R^{n+1})}\lesssim\norm{F}_{L_x^{p_1}L_t^{p_2}(\R^{n+1})}.
\]
\end{maintheorem}

This is Theorem~\ref{thm:sufficiency_1}. The second part is the case $\alpha=1$, since $K_1*F=2\pi^{\frac{n-1}2}v$.

\subsection{Methods}

In the plane, we conjugate $I^{1,1}_{\alpha,\beta}$ by the rotation. The conjugated kernel is a product of powers of the distances to two oblique lines through the origin. At every point $(u,t)$ the larger of these distances is at least a constant multiple of $|u|$. When $\delta_2>0$, this shows that the kernel is dominated by $|u|^{\delta_1-1}$ times a sum of two one-dimensional fractional integral kernels in $t$, centred on the two lines; when $\delta_2=0$, the kernel can be integrated in $t$ directly. The estimate follows from Minkowski's inequality and the one-dimensional Hardy--Littlewood--Sobolev inequality, with the sharp dependence on $\theta$. The result for $\mathcal H_\alpha$ is the case $\alpha=\beta$, $\theta=\pm\pi/4$.

In higher dimensions this argument, used in \cite{ShXY}, still applies when $\delta_2$ is small, namely when $\delta_2\le\alpha-\frac{n-1}{2}$ (Theorem~\ref{thm:sufficiency_2}). It takes absolute values and so does not see oscillation. To reach larger values of $\delta_2$ we take the Fourier transform in time. At time frequency $\tau$ the operator becomes convolution on $\R^n$ with a kernel $\mathcal G_{i\tau}$, which is an explicit modified Bessel function, and homogeneity reduces matters to $\tau=\pm1$. Away from the origin, the leading term of $\mathcal G_{\pm i}$ is a multiple of the oscillating kernel
\[
 |u|^{\alpha-\frac{n+1}{2}}e^{\mp i|u|},
\]
and the lower-order terms are controlled by the leading one. These are the kernels that occur in the theory of Bochner--Riesz operators of negative order \cite{Borjeson1986,Bak,Gutierrez2000,ChoKimLeeShim2005} and in uniform Sobolev and resolvent estimates \cite{KenigRuizSogge,Gutierrez2004,KwonLee}. We use the form given by Ournycheva \cite{Ournycheva}. This yields
\[
 \norm{\mathcal G_{i\tau}*g}_{L^{q_1}(\R^n)}\lesssim|\tau|^{-\delta_2}\norm{g}_{L^{p_1}(\R^n)}.
\]
Since $p_1<2<q_1$, the estimate passes to functions with values in $L^2_\tau$. Plancherel's theorem and fractional integration in time then give the mixed-norm bound when $p_2\le2\le q_2$ (Theorem~\ref{thm:sufficiency_1}). The remaining exponents are reached by interpolation between the two theorems, and it is here that the condition $\alpha\ge\frac34$ for $n=2$ is used.

Necessity is proved by testing on cylinders, on truncated cones with and without a power weight, and on thin sets along a light ray. The weight gives the strict inequality for $p_1$.

\subsection{Further questions}

The following problems are left open here.
\begin{enumerate}
\item For $n=2$ and $\frac12<\alpha<\frac34$, is \eqref{intro:N} sufficient?
\item For $\alpha\le\frac{n-1}{2}$, Theorem~\ref{intro:C} requires $p_2\le2\le q_2$. Which other exponents are admissible, and is \eqref{intro:N} necessary? This range contains the wave equation, $\alpha=1$, in dimensions $n\ge3$.
\item Which exponents are admissible when the order of the norms is reversed, with space taken first? For $\alpha=1$ this is the problem of inhomogeneous Strichartz estimates.
\item Which estimates hold for the kernel $\bigl|t^2-|u|^2\bigr|^{\alpha-\frac{n+1}{2}}$ on the whole space when $n\ge2$? The analogue in the plane is $\mathcal H_\alpha$.
\end{enumerate}

\subsection{Organization}

Section~2 states the results on product fractional integrals, treats rotated mixed norms, and recalls the Hardy--Littlewood--Sobolev inequality. Section~3 states the results on $\widetilde I_\alpha$ and recalls Oberlin's theorem. Theorem~\ref{main thm rtt in 2} is proved in Section~4 and Theorem~\ref{thm:HRP_mx} in Section~5. Section~6 contains the Fourier-analytic argument and the proof of Theorem~\ref{thm:sufficiency_1}, which includes Theorem~\ref{intro:C}, Section~7 the proof of Theorem~\ref{thm:sufficiency_2}, and Section~8 the interpolation and the necessity of \eqref{intro:N}.

We write $A\lesssim B$ if $A\le CB$ with a constant $C$ independent of the functions involved, and $A\approx B$ if $A\lesssim B$ and $B\lesssim A$. The conjugate exponent of $p$ is $p'$.

\section{Product fractional integrals and rotated mixed norms in the plane}

\subsection{Product fractional integrals in mixed norms}

The product fractional integral on $\mathbb R^n\times\mathbb R^m$ is given by
\[
 I^{n,m}_{\alpha,\beta}f(x,y) 
= \int_{\mathbb{R}^n \times \mathbb{R}^m} |u|^{\alpha-n} |t|^{\beta-m} 
f(x-u, y-t) \, du \, dt,
\]
for $0<\alpha<n$ and $0<\beta<m$.
Our mixed-norm convention is
\begin{equation*}\label{eq:mixeddefinition}
 \norm{f}_{L_x^{p_1}L_y^{p_2}(\R^{n+m})}
 =\left[\int_{\R^n}
       \left(\int_{\R^m} |f(x,y)|^{p_2}\dd y\right)^{p_1/p_2}\dd x
   \right]^{1/p_1}.
\end{equation*}
Thus the $y$-norm is taken first and the $x$-norm second. In the reverse order, we write
\begin{equation*}
 \norm{f}_{L_y^{p_2}L_x^{p_1}(\R^{m+n})}
 =\left[\int_{\R^m}
       \left(\int_{\R^n}|f(x,y)|^{p_1}\dd x\right)^{p_2/p_1}\dd y
   \right]^{1/p_2}.
\end{equation*}
These norms are not generally equal. 
\begin{theorem}\label{prd mix no wgh}
    Let $1 < p_1, p_2, q_1, q_2 < \infty$, $0<\alpha<n$ and $0<\beta<m$. The mixed-norm inequality
\begin{equation}\label{mixed ineq}
   \norm{I^{n,m}_{\alpha,\beta} f}_{L_x^{q_1}L_y^{q_2}(\R^{n+m})} \lesssim \norm{f}_{L_x^{p_1}L_y^{p_2}(\R^{n+m})}
\end{equation}
holds for all $f\geqslant 0$ if and only if 
\begin{equation}\label{mixed iff cdn}
    \frac{\alpha}{n} = \frac{1}{p_1} - \frac{1}{q_1}
\quad\text{and}\quad 
\frac{\beta}{m} = \frac{1}{p_2} - \frac{1}{q_2}.
\end{equation}
\end{theorem}

\begin{proof}
Suppose that \eqref{mixed iff cdn} holds. Then $p_1<q_1$ and $p_2<q_2$. For $f\ge0$, write $f_x(y)=f(x,y)$ and let $I_\beta$ denote the fractional integral of order $\beta$ on $\R^m$. Then
\[
 I^{n,m}_{\alpha,\beta}f(x,y)=\int_{\R^n}|u|^{\alpha-n}\,(I_\beta f_{x-u})(y)\dd u.
\]
By Minkowski's integral inequality and the Hardy--Littlewood--Sobolev inequality on $\R^m$ (Subsection~\ref{subsec:hls}),
\[
 \norm{I^{n,m}_{\alpha,\beta}f(x,\cdot)}_{L^{q_2}(\R^m)}
 \lesssim\int_{\R^n}|u|^{\alpha-n}\norm{f_{x-u}}_{L^{p_2}(\R^m)}\dd u.
\]
The right side is the fractional integral of order $\alpha$ on $\R^n$ of the function $x\mapsto\norm{f_x}_{L^{p_2}(\R^m)}$. The Hardy--Littlewood--Sobolev inequality on $\R^n$ now gives \eqref{mixed ineq}.

Conversely, suppose that \eqref{mixed ineq} holds. Let $f$ be the indicator of the unit cube of $\R^{n+m}$ and, for $r,s>0$, put $f_{r,s}(x,y)=f(rx,sy)$. Then
\[
 I^{n,m}_{\alpha,\beta}f_{r,s}(x,y)=r^{-\alpha}s^{-\beta}\,(I^{n,m}_{\alpha,\beta}f)(rx,sy),
\]
and \eqref{mixed ineq} for $f_{r,s}$ becomes
\[
 r^{-\alpha-\frac n{q_1}+\frac n{p_1}}\,s^{-\beta-\frac m{q_2}+\frac m{p_2}}\,
 \norm{I^{n,m}_{\alpha,\beta}f}_{L_x^{q_1}L_y^{q_2}}\lesssim\norm{f}_{L_x^{p_1}L_y^{p_2}},
\]
uniformly in $r$ and $s$. The norm on the left is positive, and it is finite by \eqref{mixed ineq}. Letting $r$ and $s$ tend separately to $0$ and to $\infty$ forces both exponents to vanish, which is \eqref{mixed iff cdn}.
\end{proof}

\begin{remark}\label{prd mix no wgh rmk}
Interchanging the order of integration and applying the same proof with the two variables exchanged shows that \eqref{mixed iff cdn} is also necessary and sufficient for
\[
 \norm{I^{n,m}_{\alpha,\beta} f}_{L_y^{q_2}L_x^{q_1}(\R^{m+n})}\lesssim
 \norm{f}_{L_y^{p_2}L_x^{p_1}(\R^{m+n})}\]
to hold for all $f\geqslant 0$.
\end{remark}

\subsection{Product fractional integrals in rotated planar coordinates}

We now specialize to $n=m=1$ and examine the effect of rotating the two
coordinate directions in which the mixed norm is taken. Let $R_\theta$ denote counterclockwise rotation through the signed angle $\theta$:
\[
 R_\theta\begin{pmatrix}x\\y\end{pmatrix}
 =\begin{pmatrix}\cos\theta&-\sin\theta\\ \sin\theta&\cos\theta\end{pmatrix}
  \begin{pmatrix}x\\y\end{pmatrix}.
\]
The induced action on functions is
\[
 (R_\theta f)(x,y)=f(R_{-\theta}(x,y)).
\]
Let $T$ be convolution with the kernel $K$: 
\[
Tf(x,y)=\iint_{\mathbb{R}^2} K(u,t)\,f(x-u,y-t)\,du\, dt.
\]
Then $R_{-\theta}TR_\theta$ is convolution with $R_{-\theta}K$: 
\begin{equation}\label{eq:Rtt_Krl}
R_{-\theta} T R_{\theta} f(x,y)=  \iint_{\mathbb{R}^2} R_{-\theta} K(u,t)\, f(x-u,y-t)\,du\,dt.    
\end{equation}
By the definition of $R_\theta f$ and a rotation of the integration variables (with Jacobian one), 
\begin{align*}
    TR_{\theta} f(x,y)
= &\iint_{\mathbb{R}^2} K\big((x,y)-(u,t)\big)\,(R_{\theta} f)(u,t)\,du\,dt\\
= &\iint_{\mathbb{R}^2} K\big((x,y)-(u,t)\big)\,
    f(R_{-\theta}(u,t))\,du\,dt\\
    = &\iint_{\mathbb{R}^2} K\big((x,y)-R_\theta (u,t)\big)\,
    f(u,t)\,du\,dt.
\end{align*}
Evaluating this identity at $R_\theta(x,y)$ gives 
\begin{align*}
    R_{-\theta} T R_{\theta} f(x,y)
= & T R_{\theta} f\big(R_\theta(x,y)\big)\\
=&\iint_{\mathbb{R}^2} K\big(R_\theta (x,y) - R_{\theta}(u,t)) \, f(u,t)\,du\,dt\\
= &  \iint_{\mathbb{R}^2} R_{-\theta} K\big((x,y)-(u,t)\big)\, f(u,t)\,du\,dt\\
= &  \iint_{\mathbb{R}^2} R_{-\theta} K(u,t)\, f(x-u,y-t)\,du\,dt.
\end{align*}
In the planar case $n=m=1$, we abbreviate $\norm{f}_{L_x^{p_1}L_y^{p_2}(\R^{n+m})}$ to $\|f\|_{L_x^{p_1}L_y^{p_2}}$. The mixed norm in coordinates rotated through $\theta$ is
 \[
\|f\|_{R_\theta(L_x^{p_1}L_y^{p_2})}=\|R_{-\theta} f\|_{L_x^{p_1}L_y^{p_2}}.
\]
The next theorem characterizes boundedness in a frame whose axes are not
aligned with those of the product kernel.

\begin{theorem}\label{main thm rtt in 2}
   Let $1<p_j,q_j<\infty$, $\delta_j={1}/{p_j}-{1}/{q_j}$ for $j=1,2$, $0<\alpha,\beta<1$ and $0<\theta<\pi/2$. The inequality
   \[
\| I_{\alpha,\beta}^{1,1} f \|_{R_\theta(L_x^{q_1}L_y^{q_2})} \lesssim \| f \|_{R_\theta(L_x^{p_1}L_y^{p_2})},
\]
holds for all $f\geqslant 0$ if and only if 
\begin{equation*}\label{ncss rtt in 2}
    0 \le \delta_2
      = \alpha+\beta-\delta_1
      \le \min\{\alpha,\beta\},
\end{equation*}
which is equivalent to 
\begin{align}
    &\alpha+\beta=\delta_1+\delta_2,\qquad \label{ncss 1 rtt in 2}\\
    &0\le\delta_2\le \alpha,\beta\le\delta_1\label{ncss 2 rtt in 2}.
\end{align}
Under these conditions, the operator norm satisfies
\begin{equation}\label{eq:sharpangle}
 \norm{I^{1,1}_{\alpha,\beta}}_{R_\theta(L_x^{p_1}L_y^{p_2})\to R_\theta(L_x^{q_1}L_y^{q_2})}
 \approx(\sin\theta)^{\alpha-\delta_1}(\cos\theta)^{\beta-\delta_1},
\end{equation}
where the implicit constants depend on $p_1,p_2,q_1,q_2,\alpha,\beta$ but not on $\theta$. In particular, the norm remains bounded as $\theta\to0^+$ if and only if $\alpha=\delta_1$, and as $\theta\to(\pi/2)^-$ if and only if $\beta=\delta_1$.
\end{theorem}

\begin{remark}\label{theta [0,pi/2)]}
Interchanging the coordinate axes leaves $p_1$ as the outer exponent and $p_2$ as the inner exponent, but puts the $x$-integration first:
    \[
\|f\|_{L_y^{p_1}L_x^{p_2}}=\left[\int_{\mathbb R}\left(\int_{\mathbb R} |f(x,y)|^{p_2}dx\right)^{\frac{p_1}{p_2}} dy\right]^{1/p_1}.
    \]
    Interchanging $x$ and $y$ in the proof of Theorem~\ref{main thm rtt in 2} also interchanges the orders $\alpha$ and $\beta$. Since the conditions on these orders are symmetric, the estimate
    \[
\| I_{\alpha,\beta}^{1,1} f \|_{R_\theta(L_y^{q_1}L_x^{q_2})} 
\lesssim
\| f \|_{R_\theta(L_y^{p_1}L_x^{p_2})},
\]
holds for every $f\geqslant 0$ if and only if conditions~\eqref{ncss 1 rtt in 2} and~\eqref{ncss 2 rtt in 2} are satisfied, under the hypotheses on the exponents and the angle in Theorem~\ref{main thm rtt in 2}. Here $\|f\|_{R_\theta(L_y^{p_1}L_x^{p_2})}=\|R_{-\theta}f\|_{L_y^{p_1}L_x^{p_2}}$. A rotation through $\pi/2$ interchanges the coordinate axes, so
\[
\|f\|_{R_{\pi/2}(L_x^{p_1}L_y^{p_2})}=\|f\|_{L_y^{p_1}L_x^{p_2}},
\]
and the same criterion applies for $\pi/2<\theta<\pi$, including the estimate with the order of the mixed norm reversed.

A rotation through $\pi$ reverses both coordinate directions without changing either integral. Thus the estimates repeat on $[\pi,2\pi)$:
    \[
\|f\|_{R_{\theta+\pi}(L_x^{p_1}L_y^{p_2})}=\|f\|_{R_{\theta}(L_x^{p_1}L_y^{p_2})}.
    \]

When the axes are aligned, Theorem~\ref{prd mix no wgh} and Remark~\ref{prd mix no wgh rmk} give
\begin{align*}
 (\alpha,\beta)&=(\delta_1,\delta_2) &&\text{if }\theta=0,\\
 (\alpha,\beta)&=(\delta_2,\delta_1) &&\text{if }\theta=\pi/2.
\end{align*}
\end{remark}

We collect the boundedness conditions for all angles.
\begin{summary}\label{sum:prd_frc_bdd}
Let $1<p_j,q_j<\infty$, $\delta_j=1/p_j-1/q_j$ for $j=1,2$, $0<\alpha,\beta<1$ and $0\leqslant\theta<2\pi$.
\begin{enumerate}
\item If $\theta$ is $0$, $\pi/2$, $\pi$ or $3\pi/2$, then $I^{1,1}_{\alpha,\beta}$ is bounded from $R_\theta(L_x^{p_1}L_y^{p_2})$ to $R_\theta(L_x^{q_1}L_y^{q_2})$ if and only if
    \[
(\alpha,\beta)=\begin{cases}(\delta_1,\delta_2),&\theta=0,\pi,\\(\delta_2,\delta_1),&\theta=\pi/2,3\pi/2.\end{cases}
\]
\item For every other angle, $I^{1,1}_{\alpha,\beta}$ is bounded from $R_\theta(L_x^{p_1}L_y^{p_2})$ to $R_\theta(L_x^{q_1}L_y^{q_2})$ if and only if 
\[
 0 \le \delta_2
      = \alpha+\beta-\delta_1
      \le \min\{\alpha,\beta\}.
\]
\end{enumerate}

At an aligned angle, each gain equals the order in the corresponding coordinate direction. At an oblique angle, only the sum is fixed; the individual gains range over the segment specified in the second case. By \eqref{eq:sharpangle}, the operator norm stays bounded as the axes approach an aligned position exactly when the estimate also holds in that position.
\end{summary}

\subsection{The product and hyperbolic Riesz potentials in the plane}

For $0<\alpha<1$, define the planar potential
\[
\mathcal H_\alpha f(x,y) = \int_{\mathbb{R}^2} |t^2 - u^2|^{\alpha - 1} f(x-u, y-t)\, du\, dt,
\]
and the product fractional integral with two equal orders,
\[
I^{1,1}_{\alpha,\alpha} f(x,y) = \int_{\mathbb{R}^2} |u|^{\alpha - 1} |t|^{\alpha - 1} f(x-u, y-t)\, du\, dt.
\]
The kernel of $\mathcal H_\alpha$ is supported on the whole plane; the kernel of $\widetilde I_\alpha$ is supported on the forward cone. The product kernel is singular on the coordinate axes. A counterclockwise rotation through $\pi/4$ carries these axes to the lines $|u|=|t|$, where the kernel of $\mathcal H_\alpha$ is singular.

\begin{theorem}\label{thm:HRP_mx}
    Let $1<p_j,q_j<\infty$, $\delta_j=1/p_j-1/q_j$ for $j=1,2$, and $0<\alpha<1$. The full-plane hyperbolic Riesz potential $\mathcal H_\alpha$ is bounded from $L_x^{p_1}L_y^{p_2}$ to $L_x^{q_1}L_y^{q_2}$ if and only if 
    \[
    0 \le \delta_2
      = 2\alpha-\delta_1
      \le \alpha,
  \]
  which is equivalent to 
  \[
  2\alpha=\delta_1+\delta_2, \qquad 0\le\delta_2\le\delta_1.
  \]
 The same conditions characterize boundedness from $L_y^{p_1}L_x^{p_2}$ to $L_y^{q_1}L_x^{q_2}$, where the $x$-norm is taken first.
\end{theorem}

\subsection{The Hardy--Littlewood--Sobolev inequality}
\label{subsec:hls}

We recall the Hardy--Littlewood--Sobolev inequality on $\R^d$.

\begin{theorem}[Hardy--Littlewood--Sobolev inequality]
Let \(d\geq 1\) and \(0<\sigma<d\). Define the Riesz potential of order
\(\sigma\) on \(\mathbb{R}^d\) by
\[
I_\sigma g(z)
  = \int_{\mathbb{R}^d} \frac{g(z-w)}{|w|^{d-\sigma}}\,dw.
\]
If \(1<p<q<\infty\) and
\[
\frac{1}{p}-\frac{1}{q}=\frac{\sigma}{d},
\]
then there exists a constant \(C=C(d,\sigma,p)\) such that
\[
\|I_\sigma g\|_{L^q(\mathbb{R}^d)}
  \leq C\|g\|_{L^p(\mathbb{R}^d)}
\]
for every \(g\in L^p(\mathbb{R}^d)\). 
\end{theorem}

In our notation, let \(1<p_i<q_i<\infty\) and set
\(\delta_i=1/p_i-1/q_i\) for \(i=1,2\).
The potential orders are \(n\delta_1\) in \(x\) and \(\delta_2\) in \(y\).
Applying the theorem in dimensions \(n\) and \(1\), respectively, gives
\begin{align*}
\left\|\int_{\mathbb{R}^n}
  \frac{g(x-u)}{|u|^{n-n\delta_1}}\,du\right\|_{L_x^{q_1}}
  &\leq C_1\|g\|_{L_x^{p_1}}, \\
\left\|\int_{\mathbb{R}}
  \frac{h(y-t)}{|t|^{1-\delta_2}}\,dt\right\|_{L_y^{q_2}}
  &\leq C_2\|h\|_{L_y^{p_2}}.
\end{align*}

\begin{notation}
We write $f_x(y)=f(x,y)$. An operator acting on functions of $y$ alone, such as a one-dimensional fractional integral, is applied to $f_x$ for each fixed $x$.
\end{notation}

\section{The hyperbolic Riesz potential in higher dimensions}
We now consider the hyperbolic Riesz potential
\begin{equation*}
     \widetilde{I}_\alpha f(x,y)=\int_{\R^{n+1}}\left(t^2-|u|^2\right)^{\alpha-\frac{n+1}{2}}\ind_{\{t>|u|\}}f(x-u,y-t)dudt,
\end{equation*}
with $n\geq2$. The condition $\alpha>(n-1)/2$ ensures local integrability along the cone boundary. Indeed, truncating the double-cone kernel $\Lambda(u,t)=\ind_{\{|t|>|u|\}}(t^2-|u|^2)^{\alpha-\frac{n+1}{2}}$ to $\Lambda_N=\Lambda\ind_{\{|t|\leq N\}}$, we obtain
\begin{align*}
 \norm{\Lambda_N}_1
 &=2|\mathbb S^{n-1}|\int_0^N\int_0^t
              r^{n-1}(t^2-r^2)^{\alpha-\frac{n+1}{2}}\dd r\dd t\\
 &=2|\mathbb S^{n-1}|\left[\int_0^1s^{n-1}(1-s^2)^{\alpha-\frac{n+1}{2}}\dd s\right]
              \int_0^N t^{2\alpha-1}\dd t<\infty.
\end{align*}
The second equality follows from the substitution $r=ts$; the integral in $t$ is finite because $2\alpha>0$. In the definition of $\widetilde I_\alpha$, the factor $\ind_{\{t>|u|\}}$ restricts integration to the interior of the forward light cone in $\mathbb R^{n+1}$. The corresponding extension of the theory to the whole space uses the kernel $\big|t^2-|u|^2\big|^{\alpha-(n+1)/2}$. When $m=1$, we use the same mixed-norm convention for the target space $L_x^{q_1}L_y^{q_2}$ as for the domain:
\[
\norm{f}_{L_x^{p_1}L_y^{p_2}}
 =\left[\int_{\R^n}
       \left(\int_{\R} |f(x,y)|^{p_2}\dd y\right)^{p_1/p_2}\dd x
   \right]^{1/p_1}.
\]

The following theorem characterizes boundedness in this order of integration.
\begin{theorem}\label{thm:main}
Let $1<p_j,q_j<\infty$ and $\delta_j=1/p_j-1/q_j$ for $j=1,2$. Suppose that
\begin{equation}\tag{S}\label{eq:S}
\left\{\begin{array}{ll}
    {3}/{4}\le\alpha<3/2 \qquad &\text{if } n=2,\\
   (n-1)/2<\alpha<(n+1)/2 \qquad &\text{if }n\ge 3,
\end{array}
\right.
\end{equation}
Then the estimate
\begin{equation}\tag{Main}\label{eq:bdd_xy}
    \|\widetilde{I}_{\alpha} f\|_{L_x^{q_1}L_y^{q_2}}
\leq
C \|f\|_{L_x^{p_1}L_y^{p_2}}
\end{equation}
holds if and only if
\begin{equation}\tag{N}\label{eq:N}
\boxed{  \begin{gathered}
n\delta_1+\delta_2=2\alpha,\qquad
 0\le\delta_2\le\delta_1,\\
 \frac{n}{p_1'}<\frac{n+1-2\alpha}{2},\qquad
 \frac{n}{q_1}<\frac{n+1-2\alpha}{2}.
 \end{gathered}}
\end{equation}
\end{theorem}
The necessity argument uses only $\alpha>(n-1)/2$, not \eqref{eq:S}. (For smaller $\alpha$ the integral defining $\widetilde I_\alpha f$ diverges for suitable $f\ge0$.) Since $\delta_1,\delta_2<1$, the first condition in \eqref{eq:N} already forces $\alpha<(n+1)/2$. When $n=2$ and $\frac12<\alpha<\frac34$, the conditions \eqref{eq:N} are therefore necessary, but we do not know whether they are sufficient; the next two theorems give partial results in that range. For sufficiency, we interpolate between the estimates in the next two theorems.
\begin{theorem}\label{thm:sufficiency_1}
Let $n\geq2$, $\frac12\le\alpha<\frac{n+1}2$, and $1<p_j,q_j<\infty$ for $j=1,2$, and let $K_\alpha$ be the normalized forward kernel defined in Subsection~\ref{subsec:oberlin-forward-cone}. If \eqref{eq:N} holds and $p_2\leq2\leq q_2$, then
\begin{equation}\label{eq:Kalpha_mixed}
 \norm{K_\alpha*f}_{L_x^{q_1}L_y^{q_2}}\lesssim\norm{f}_{L_x^{p_1}L_y^{p_2}},\qquad f\in C_c^\infty(\R^{n+1}).
\end{equation}
In particular, if $\alpha>\frac{n-1}2$, then \eqref{eq:bdd_xy} holds.
\end{theorem}
\begin{theorem}\label{thm:sufficiency_2}
Let $n\geq2$, $\frac{n-1}2<\alpha<\frac{n+1}2$, and $1<p_j,q_j<\infty$ for $j=1,2$. If
\[
 n\delta_1+\delta_2=2\alpha\qquad\text{and}\qquad 0\le\delta_2\leq\alpha-\frac{n-1}{2},
\]
then \eqref{eq:bdd_xy} holds.
\end{theorem}

The hypotheses of Theorem~\ref{thm:sufficiency_2} imply \eqref{eq:N}. Indeed,
\[
 \frac1{p_1'}+\frac1{q_1}=1-\delta_1=\frac{n-2\alpha+\delta_2}{n}\le\frac{n+1-2\alpha}{2n},
\]
and both terms on the left are positive, which gives the two strict inequalities. Also $n\delta_1=2\alpha-\delta_2\ge\alpha+\frac{n-1}2$, so
\[
 n(\delta_1-\delta_2)\ge\alpha+\frac{n-1}2-n\left(\alpha-\frac{n-1}2\right)=(n-1)\left(\frac{n+1}2-\alpha\right)>0 .
\]
The range of $\alpha$ in Theorem~\ref{thm:sufficiency_1} is that of Theorem~\ref{thm:oberlin-alpha}. For $\alpha\le\frac{n-1}2$ the kernel $K_\alpha$ is a distribution, singular on the cone. This range contains the wave equation, $\alpha=1$, in dimensions $n\ge3$.

Theorem~\ref{thm:sufficiency_2} follows from \cite[Theorems~2.12(i) and~2.14(i)]{ShXY}. We include the proof for completeness.

\subsection{Parameters and preliminary identities}
Define
\begin{equation*}\label{eq:coordinates}
 a=\frac1{p_1'}=1-\frac1{p_1},\quad b=\frac1{q_1},\quad
 c=\frac1{p_2'}=1-\frac1{p_2},\quad d=\frac1{q_2}.
\end{equation*}
These four coordinates are positive. Their definitions and \eqref{eq:N} give
\begin{align*}
&1-\delta_1=a+b,\quad 1-\delta_2=c+d,\\
& \delta_1=(1-a)-b=1-(a+b), 
 \delta_2=(1-c)-d=1-(c+d),\\
& n(1-\delta_1)+(1-\delta_2)=n+1-(n\delta_1+\delta_2)=n+1-2\alpha,\\
& \delta_2\le\delta_1\iff1-\delta_1\le1-\delta_2\iff a+b\le c+d.
\end{align*}
In particular, $0\le\delta_1,\delta_2<1$. Two useful consequences are
\begin{align}
 (n+1)\delta_1&=n\delta_1+\delta_1\ge n\delta_1+\delta_2=2\alpha \qquad \Rightarrow
 & \delta_1&\ge\frac{2\alpha}{n+1},\label{eq:spatial-gain}\\
 n\delta_1&=2\alpha-\delta_2\le2\alpha,
 & n(1-\delta_1)&=n-2\alpha+\delta_2.\label{eq:spatial-scaling}
\end{align}

\subsection{Oberlin's estimate for the forward light cone}
\label{subsec:oberlin-forward-cone}

Let $n\geq 2$. For $\alpha>(n-1)/2$, define
\[
K_\alpha(u,t)
=
\frac{(t^2-|u|^2)^{\alpha-\frac{n+1}{2}}}
     {\Gamma\!\left(\alpha-\frac{n-1}{2}\right)}\mathbf{1}_{\{t>|u|\}}.
\]
Thus, for $\alpha>(n-1)/2$, the two operators are related by
\[
  \Gamma\!\left(\alpha-\frac{n-1}{2}\right)(K_\alpha*f)(x,y)
  = \widetilde{I}_\alpha f(x,y).
\]
For smaller values of $\alpha$, the normalized kernel $K_\alpha$
is understood by analytic continuation as a distribution.

The following characterization combines Oberlin's convolution estimate with the corresponding necessity argument; see \cite[Theorem~1 and \S3]{Oberlin1989} and \cite[\S1]{ChoKimLeeShim}.

\begin{theorem}
\label{thm:oberlin-alpha}
Let
\[
\frac12\leq\alpha<\frac{n+1}{2},
\qquad 1\leq p,q\leq\infty.
\]
The estimate
\[
\|K_\alpha*f\|_{L^q(\mathbb{R}^{n+1})}
\lesssim \|f\|_{L^p(\mathbb{R}^{n+1})}
\qquad\text{for every }f\in\mathcal{S}(\mathbb{R}^{n+1})
\]
holds if and only if
\[
\frac1p-\frac1q=\frac{2\alpha}{n+1}
\qquad\text{and}\qquad
\frac{n-1}{2n}+\frac{\alpha}{n}
<
\frac1p
<
\frac{n+1}{2n}+\frac{(n-1)\alpha}{n(n+1)}.
\]
\end{theorem}
Theorem~\ref{thm:oberlin-alpha} concerns the unmixed case. For the mixed norms considered here we separate the variables $u$ and $t$ and relate the resulting operators to classical fractional integrals in their respective variables.

\section{Proof of Theorem \ref{main thm rtt in 2}}

To prove necessity in Theorem~\ref{main thm rtt in 2}, fix $\varrho,h>0$ and set $g_{\varrho,h}=\mathbf{1}_{[0,\varrho]\times[0,h]}$. The product structure gives 
\[
I^{1,1}_{\alpha,\beta} g_{\varrho,h} (x,y)= I^1_{\alpha} \mathbf 1_{[0,\varrho]}(x)\; I^1_{\beta} \mathbf 1_{[0,h]}(y) \geqslant \varrho^\alpha h^\beta g_{\varrho,h}(x,y).
\]
Indeed, since $|y-t|\le h$ for $y,t\in[0,h]$ and $\beta-1<0$,
\begin{align*}
    I^1_{\beta} \mathbf{1}_{[0,h]}(y) 
=& \int_{\mathbb{R}} |y-t|^{\beta-1} \mathbf{1}_{[0,h]}(t)\, dt\\
=& \int_0^{h} |y-t|^{\beta-1}\, dt\\
\geqslant& h^\beta \quad \forall y\in[0,h],
\end{align*}
and the same argument in the $x$ variable gives
\[
I^1_{\alpha} \mathbf{1}_{[0,\varrho]}(x) \geqslant \varrho^\alpha\quad \forall x\in[0,\varrho].
\]

\begin{enumerate}
    \item {Let $\varrho =h$.} 
The input and output norms satisfy 
\[
\|g_{\varrho,\varrho}\|_{R_\theta(L_x^{p_1}L_y^{p_2})} \leqslant \left( \frac{\varrho}{|\cos \theta|} \right)^{\frac{1}{p_2}} \ \varrho^{\frac{1}{p_1}}\left( |\sin \theta| + |\cos \theta| \right)^{\frac{1}{p_1}}
\]
and 
\[
\| I^{1,1}_{\alpha,\beta} g_{\varrho,\varrho} \|_{R_\theta(L_x^{q_1}L_y^{q_2})} \geqslant  \varrho^{\alpha+\beta} \left( \frac{\varrho}{\max\{|\sin\theta|,|\cos\theta|\}} \right)^{\frac{1}{q_2}} \ \varrho^{\frac{1}{q_1}}\Big| |\sin \theta| - |\cos \theta| \Big|^{\frac{1}{q_1}}.
\]
Thus, if $|\sin\theta|\ne|\cos\theta|$, boundedness forces
    \[
\varrho^{\alpha+\beta+\frac{1}{q_2}-\frac{1}{p_2}+\frac{1}{q_1}-\frac{1}{p_1}} \lesssim 1
\]
for all $\varrho >0$. At $\theta=\pi/4$, the displayed lower bound vanishes; taking $h=2\varrho$ yields a nonzero lower bound with the same power of $\varrho$. Letting $\varrho$ tend to zero and infinity gives \eqref{ncss 1 rtt in 2}.

\item Take $\varrho =1$ and $h=N$, with $N$ sufficiently large. The corresponding bounds are 
\[
\|g_{1,N}\|_{R_\theta(L_x^{p_1}L_y^{p_2})} \leqslant \left( \frac{1}{|\sin \theta|} \right)^{\frac{1}{p_2}} \ \left( N|\sin \theta| + |\cos \theta| \right)^{\frac{1}{p_1}}
\]
and 
\[
\| I^{1,1}_{\alpha,\beta} g_{1,N} \|_{R_\theta(L_x^{q_1}L_y^{q_2})} \geqslant  N^\beta \left( \frac{1}{|\sin \theta|} \right)^{\frac{1}{q_2}} \ \Big| N|\sin \theta| - |\cos \theta| \Big|^{\frac{1}{q_1}}.
\]
The operator bound therefore gives $N^{\beta+1/q_1-1/p_1}\lesssim 1$ as $N\to\infty$. Hence $\beta\leqslant\delta_1$, and \eqref{ncss 1 rtt in 2} gives $\delta_2\leqslant\alpha$.
\item Taking $\varrho =N$ and $h=1$ instead gives 
\[
\|g_{N,1}\|_{R_\theta(L_x^{p_1}L_y^{p_2})} \leqslant \left( \frac{1}{|\cos \theta|} \right)^{\frac{1}{p_2}} \ \left( N|\cos \theta| + |\sin \theta| \right)^{\frac{1}{p_1}}
\]
and
\[
\| I^{1,1}_{\alpha,\beta} g_{N,1} \|_{R_\theta(L_x^{q_1}L_y^{q_2})} \geqslant  N^\alpha \left( \frac{1}{|\cos \theta|} \right)^{\frac{1}{q_2}} \ \Big| N|\cos \theta| - |\sin \theta| \Big|^{\frac{1}{q_1}}.
\]
In this case, $N^{\alpha+1/q_1-1/p_1}\lesssim 1$ as $N\to\infty$. Thus $\alpha\leqslant\delta_1$, and \eqref{ncss 1 rtt in 2} gives $\delta_2\leqslant\beta$.
\end{enumerate}
The last two tests give the upper and lower bounds on the fractional orders in \eqref{ncss 2 rtt in 2}; we now verify the individual exponent inequalities.

Put $\mu=\alpha+\beta$. The planar Riesz potential of order $\mu$ is
\[
I_{\mu} f(x,y)=\int_{\mathbb{R}^2} (u^2+t^2)^{(\mu-2)/2} f(x-u,y-t)\,du\,dt.
\]
The weighted arithmetic--geometric mean inequality implies 
\[
\varrho^{1-\lambda}h^{\lambda}\leqslant\sqrt{\varrho^2+h^2}\quad \forall \varrho,h\geqslant0,\ \forall \lambda\in[0,1].
\]
Taking $\varrho =|u|$, $h=|t|$, and $\lambda=(1-\beta)/(2-\mu)$ and raising both sides
to the negative power $\mu-2$ shows that, for $f\ge0$,
\[
I_{\alpha+\beta} f(x,y)\leqslant I^{1,1}_{\alpha,\beta} f(x,y).
\]
The assumed estimate for the product integral therefore implies boundedness of $I_{\alpha+\beta}$ from $R_{\theta}(L_x^{p_1}L_y^{p_2})$ to $R_{\theta}(L_x^{q_1}L_y^{q_2})$. The radial kernel of $I_\mu$ is rotation invariant, so
\begin{equation*}\label{Rsz sym}
    R_{-\theta} I_{\mu} R_\theta f = I_{\mu} f.
\end{equation*}
In particular, the boundedness of $I_{\mu}$ from $R_{\theta}(L_x^{p_1}L_y^{p_2})$ to $R_{\theta}(L_x^{q_1}L_y^{q_2})$ does not depend on $\theta$. The necessary conditions for mixed-norm boundedness of the Riesz potential \cite{DAdBa,TCheSn} now yield $p_1\leqslant q_1$ and $p_2\leqslant q_2$. 
%A direct translation argument for the inner exponent is included in Appendix~\ref{app:product-translation}.

To prove sufficiency and the upper bound in \eqref{eq:sharpangle}, we conjugate the operator by the rotation. The desired estimate becomes
\[
\| R_{-\theta} I_{\alpha,\beta}^{1,1} R_{\theta} f \|_{L_x^{q_1}L_y^{q_2}} \lesssim(\sin\theta)^{\alpha-\delta_1}(\cos\theta)^{\beta-\delta_1}\|f\|_{L_x^{p_1}L_y^{p_2}}.
\]
By \eqref{eq:Rtt_Krl}, $R_{-\theta} I_{\alpha,\beta}^{1,1} R_{\theta}$ is convolution with the kernel
\begin{equation}\label{eq:rotatedkernel}
\begin{aligned}
 k_\theta(u,t)&=|u\cos\theta-t\sin\theta|^{\alpha-1}\,|u\sin\theta+t\cos\theta|^{\beta-1}\\
 &=(\sin\theta)^{\alpha-1}(\cos\theta)^{\beta-1}A^{\alpha-1}B^{\beta-1},
\end{aligned}
\end{equation}
where
\[
 A=|t-u\cot\theta|,\qquad B=|t+u\tan\theta|.
\]
Put
\[
 M_\theta=(\sin\theta)^{\alpha-\delta_1}(\cos\theta)^{\beta-\delta_1}.
\]
For $f\ge0$, let $F(x)=\|f(x,\cdot)\|_{L^{p_2}(\mathbb{R})}$, so that $\|f\|_{L_x^{p_1}L_y^{p_2}}=\|F\|_{L^{p_1}(\mathbb{R})}$. By \eqref{ncss 2 rtt in 2}, $\delta_1\ge\max\{\alpha,\beta\}>0$, and $\delta_1<1$. We show that
\begin{equation}\label{eq:planereduction}
 \norm{R_{-\theta} I_{\alpha,\beta}^{1,1} R_{\theta} f(x,\cdot)}_{L^{q_2}(\R)}
 \lesssim M_\theta\int_\R|u|^{\delta_1-1}F(x-u)\dd u .
\end{equation}
The one-dimensional Hardy--Littlewood--Sobolev inequality in $x$, of order $\delta_1$, then gives the desired estimate.

\medskip\noindent\textbf{The case $\delta_2>0$.} By the triangle inequality,
\[
 A+B\ge|u|(\cot\theta+\tan\theta)=\frac{|u|}{\sin\theta\cos\theta},
 \qquad\text{so}\qquad
 \max\{A,B\}\ge\frac{|u|}{2\sin\theta\cos\theta}.
\]
Suppose that $A\le B$. By \eqref{ncss 1 rtt in 2}, $\beta-1=(\delta_1-1)-(\alpha-\delta_2)$. Since $\alpha\ge\delta_2$ and $\delta_1<1$,
\[
 A^{\alpha-1}B^{\beta-1}
 =A^{\delta_2-1}B^{\delta_1-1}\left(\frac AB\right)^{\alpha-\delta_2}
 \le A^{\delta_2-1}\left(\frac{|u|}{2\sin\theta\cos\theta}\right)^{\delta_1-1}.
\]
If $B\le A$, the same argument with the two factors interchanged, using $\beta\ge\delta_2$, gives this bound with $B^{\delta_2-1}$ in place of $A^{\delta_2-1}$. Inserting these bounds into \eqref{eq:rotatedkernel}, we obtain for almost every $(u,t)$
\[
 k_\theta(u,t)\le2^{1-\delta_1}M_\theta\,|u|^{\delta_1-1}
 \left(|t-u\cot\theta|^{\delta_2-1}+|t+u\tan\theta|^{\delta_2-1}\right).
\]
Hence, with $f_x(y)=f(x,y)$ and $I^1_{\delta_2}$ acting in $y$,
\[
 R_{-\theta} I_{\alpha,\beta}^{1,1} R_{\theta} f(x,y)
 \le2^{1-\delta_1}M_\theta\int_\R|u|^{\delta_1-1}
 \left[(I^1_{\delta_2}f_{x-u})(y-u\cot\theta)+(I^1_{\delta_2}f_{x-u})(y+u\tan\theta)\right]\dd u.
\]
We take the $L^{q_2}$-norm in $y$ and apply Minkowski's integral inequality. Translations in $y$ do not change the norm, and $I^1_{\delta_2}$ is bounded from $L^{p_2}(\R)$ to $L^{q_2}(\R)$ because $\delta_2>0$. This proves \eqref{eq:planereduction}.

\medskip\noindent\textbf{The case $\delta_2=0$.} Now $p_2=q_2$ and $\alpha+\beta=\delta_1<1$. The zeros in $t$ of $A$ and $B$ are at distance $|u|/(\sin\theta\cos\theta)$ from each other, so a translation and a dilation (and, if necessary, a reflection) in $t$ give
\[
 \int_\R k_\theta(u,t)\dd t
 =(\sin\theta)^{\alpha-1}(\cos\theta)^{\beta-1}
 \left(\frac{|u|}{\sin\theta\cos\theta}\right)^{\delta_1-1}
 \int_\R|v|^{\alpha-1}|1+v|^{\beta-1}\dd v
 =C_{\alpha,\beta}\,M_\theta\,|u|^{\delta_1-1}.
\]
The constant $C_{\alpha,\beta}$ is finite, since $\alpha,\beta>0$ and $\alpha+\beta<1$. Minkowski's integral inequality and translation invariance in $y$ give \eqref{eq:planereduction}.

\medskip\noindent\textbf{The lower bound for the norm.} It remains to prove the lower bound in \eqref{eq:sharpangle}. The change of variables $t\mapsto-t$ in \eqref{eq:rotatedkernel}, which preserves the mixed norms, interchanges $(\alpha,\theta)$ with $(\beta,\pi/2-\theta)$. We may therefore assume that $0<\theta\le\pi/4$. Then $\cos\theta\approx1$, and we must show that the norm is bounded below by a multiple of $(\sin\theta)^{\alpha-\delta_1}$. Take $h=1$ and $\varrho =\tan\theta$ in the function $g_{\varrho,h}$ above. In the rotated frame, the projection of $[0,\varrho]\times[0,1]$ onto the outer axis is an interval of length $\varrho \cos\theta+\sin\theta=2\sin\theta$. The length of the inner slice is a piecewise linear function on this interval, which increases from $0$ to $1/\cos\theta$ on the first half and decreases to $0$ on the second. Hence
\[
 \norm{g_{\varrho,1}}_{R_\theta(L_x^{p_1}L_y^{p_2})}\lesssim(\sin\theta)^{1/p_1},
 \qquad
 \norm{g_{\varrho,1}}_{R_\theta(L_x^{q_1}L_y^{q_2})}\gtrsim(\sin\theta)^{1/q_1}.
\]
Since $I^{1,1}_{\alpha,\beta}g_{\varrho,1}\ge \varrho^\alpha g_{\varrho,1}$ and $\varrho =\tan\theta\approx\sin\theta$, the operator norm is at least a constant multiple of
\[
 (\sin\theta)^{\alpha+\frac1{q_1}-\frac1{p_1}}=(\sin\theta)^{\alpha-\delta_1}.
\]
This completes the proof of Theorem~\ref{main thm rtt in 2}.

\section{Proof of Theorem \ref{thm:HRP_mx}}

\begin{lemma}
Conjugating the planar hyperbolic Riesz potential by a rotation gives the product fractional integral up to a constant factor:
    \begin{equation}\label{Rot in 2}
        I_{\alpha,\alpha}^{1,1} = 2^{1-\alpha}R_{-\pi/4} \mathcal H_\alpha R_{\pi/4}.
    \end{equation}
\end{lemma}

\begin{proof}
    In polar coordinates $(u,t)=(\rho\cos\theta,\rho\sin\theta)$, the quadratic form becomes $t^2-u^2=-\rho^2\cos(2\theta)$. Hence 
\[
\mathcal H_\alpha f(x,y) = \int_{0}^\infty \int_{0}^{2\pi} 
\rho^{2(\alpha - 1)} |\cos 2\theta|^{\alpha - 1}
f\big(x-\rho\cos\theta, \, y-\rho\sin\theta\big)\,
\rho \, d\theta \, d\rho.
\]
For the product integral, use
$(u,t)=(\rho\cos\phi,\rho\sin\phi)$ and set $\phi=\theta-\pi/4$. The identity $|\cos\phi\sin\phi|^{\alpha-1}=2^{1-\alpha}|\cos 2\theta|^{\alpha-1}$ and periodicity give
\[
I^{1,1}_{\alpha,\alpha} f(x,y) 
= 2^{1-\alpha} \int_{0}^\infty \int_{0}^{2\pi} 
\rho^{2(\alpha - 1)} |\cos 2\theta|^{\alpha - 1}
f\big(x-\rho\cos(\theta-\tfrac{\pi}{4}), \, y-\rho\sin(\theta-\tfrac{\pi}{4})\big)\,
\rho \, d\theta \, d\rho.
\]
To identify the rotated function in this integral, write 
\begin{align*}
    f\big( x-\rho\cos(\theta-\tfrac{\pi}{4}),\, y-\rho\sin(\theta-\tfrac{\pi}{4})\big)
= &f\Big(x-\rho \cdot \tfrac{1}{\sqrt{2}}(\cos\theta + \sin\theta),\, y-\rho \cdot \tfrac{1}{\sqrt{2}}(\sin\theta - \cos\theta)\Big)\\
= & f\Big((x,y) - \rho \cdot \tfrac{1}{\sqrt{2}}( \cos\theta + \sin\theta,\, \sin\theta - \cos\theta)\Big)\\
= &f\Big((x,y) - \rho \cdot R_{-\pi/4}( \cos\theta,\, \sin\theta)\Big)\\
= & f\Big(R_{-\pi/4} R_{\pi/4}(x,y) - \rho R_{-\pi/4}( \cos\theta,\, \sin\theta)\Big)\\
= & f\Big(R_{-\pi/4}\big(R_{\pi/4}(x,y) - \rho ( \cos\theta,\, \sin\theta)\big)\Big)\\
= & R_{\pi/4} f\Big(R_{\pi/4}(x,y) - \rho ( \cos\theta,\, \sin\theta)\Big).
\end{align*}
Substitution gives
\begin{align*}
    I^{1,1}_{\alpha,\alpha} f(x,y) = &2^{1-\alpha} \int_0^\infty \int_0^{2\pi}
\rho^{2(\alpha-1)} |\cos 2\theta|^{\alpha-1}
R_{\pi/4} f\Big(R_{\pi/4}(x,y) - \rho(\cos\theta,\, \sin\theta)\Big)
\, \rho \, d\theta \, d\rho\\
= &2^{1-\alpha}\, \mathcal H_\alpha (R_{\pi/4} f)\,\big(R_{\pi/4}(x,y)\big),
\end{align*}
which implies
\[
R_{\pi/4} I^{1,1}_{\alpha,\alpha} f(x,y) = 2^{1-\alpha} \, \mathcal H_\alpha R_{\pi/4} f(x,y).
\]
Applying $R_{-\pi/4}$ gives \eqref{Rot in 2}.
\end{proof}

Rotations preserve the ordinary $L^p(\mathbb R^2)$ norm, so \eqref{Rot in 2} gives the same $L^p$--$L^q$ boundedness range for both operators. For mixed norms, the rotation must also be applied to the coordinate directions in which the norms are taken. 

\begin{lemma}\label{hyp prd in 2}
    $\mathcal H_\alpha$ is bounded from $R_\theta(L_x^{p_1}L_y^{p_2})$ to $R_\theta(L_x^{q_1}L_y^{q_2})$ if and only if $I^{1,1}_{\alpha,\alpha}$ is bounded from $R_{\theta-\pi/4}(L_x^{p_1}L_y^{p_2})$ to $R_{\theta-\pi/4}(L_x^{q_1}L_y^{q_2})$. In this case, the operator norms satisfy
      \[
 \|I^{1,1}_{\alpha,\alpha}\|_{R_{\theta-\frac{\pi}{4}}(L_x^{p_1}L_y^{p_2})\rightarrow R_{\theta-\frac{\pi}{4}}(L_x^{q_1}L_y^{q_2})}=2^{1-\alpha}\|\mathcal H_\alpha\|_{R_\theta(L_x^{p_1}L_y^{p_2})\rightarrow R_\theta(L_x^{q_1}L_y^{q_2})}.
      \]  
\end{lemma}

\begin{proof}
   The identity \eqref{Rot in 2} and the definition of the rotated norm give
\begin{align*}
    \| I^{1,1}_{\alpha,\alpha} f \|_{R_{\theta-\frac{\pi}{4}}(L_x^{q_1}L_y^{q_2})} 
= &2^{1-\alpha} \| R_{-\frac{\pi}{4}} \mathcal H_\alpha R_{\frac{\pi}{4}} f \|_{R_{\theta-\frac{\pi}{4}}(L_x^{q_1}L_y^{q_2})}\\
= &2^{1-\alpha} \| \mathcal H_\alpha R_{\frac{\pi}{4}} f \|_{R_\theta(L_x^{q_1}L_y^{q_2})}\\
\leqslant & 2^{1-\alpha} \|\mathcal H_\alpha\|_{R_\theta(L_x^{p_1}L_y^{p_2}) \to R_\theta(L_x^{q_1}L_y^{q_2})} \, \|R_{\frac{\pi}{4}} f\|_{R_\theta(L_x^{p_1}L_y^{p_2})}\\
= & 2^{1-\alpha} \|\mathcal H_\alpha\|_{R_\theta(L_x^{p_1}L_y^{p_2}) \to R_\theta(L_x^{q_1}L_y^{q_2})} \, \|f\|_{R_{\theta-\frac{\pi}{4}}(L_x^{p_1}L_y^{p_2})}.
\end{align*}
Solving \eqref{Rot in 2} for $\mathcal H_\alpha$ gives the reverse bound:
\begin{align*}
    \|\mathcal H_\alpha f\|_{R_\theta(L_x^{q_1}L_y^{q_2})} 
=& 2^{\alpha-1} \| R_{\frac{\pi}{4}-\theta} I^{1,1}_{\alpha,\alpha} R_{-\frac{\pi}{4}} f \|_{L_x^{q_1}L_y^{q_2}}\\
= &2^{\alpha-1} \| I^{1,1}_{\alpha,\alpha} R_{-\frac{\pi}{4}} f \|_{R_{\theta-\frac{\pi}{4}}(L_x^{q_1}L_y^{q_2})}\\
\leqslant & 2^{\alpha-1} \| I^{1,1}_{\alpha,\alpha}\|_{R_{\theta-\frac{\pi}{4}}(L_x^{p_1}L_y^{p_2}) \to R_{\theta-\frac{\pi}{4}}(L_x^{q_1}L_y^{q_2})} \, \|R_{-\frac{\pi}{4}} f\|_{R_{\theta-\frac{\pi}{4}}(L_x^{p_1}L_y^{p_2})}\\
= &2^{\alpha-1} \| I^{1,1}_{\alpha,\alpha}\|_{R_{\theta-\frac{\pi}{4}}(L_x^{p_1}L_y^{p_2}) \to R_{\theta-\frac{\pi}{4}}(L_x^{q_1}L_y^{q_2})} \, \| f \|_{R_\theta(L_x^{p_1}L_y^{p_2})}.
\end{align*}
Taking the supremum over nonzero $f$ in each inequality gives
\[
 \|I^{1,1}_{\alpha,\alpha}\|_{R_{\theta-\frac{\pi}{4}}(L_x^{p_1}L_y^{p_2}) \to R_{\theta-\frac{\pi}{4}}(L_x^{q_1}L_y^{q_2})}=2^{1-\alpha}\|\mathcal H_\alpha \|_{R_\theta(L_x^{p_1}L_y^{p_2}) \to R_\theta(L_x^{q_1}L_y^{q_2})}
.
\]
\end{proof}

\begin{proof}[Proof of Theorem \ref{thm:HRP_mx}]

 A rotation by $\pi/2$ interchanges the order of integration in the mixed norm:
   \begin{equation*}\label{Rtt 90 = ord chng}
      \|f\|_{R_{\pi/2}(L_x^{p_1}L_y^{p_2})} = \|f\|_{L_y^{p_1} L_x^{p_2}}.
   \end{equation*} 
By Lemma~\ref{hyp prd in 2}, $\mathcal H_\alpha$ is bounded from $L_y^{p_1} L_x^{p_2}(\mathbb{R}^2)$ to $L_y^{q_1} L_x^{q_2}(\mathbb{R}^2)$ if and only if $I^{1,1}_{\alpha,\alpha}$ is bounded from $R_{\pi/4}(L_x^{p_1}L_y^{p_2})$ to $R_{\pi/4}(L_x^{q_1}L_y^{q_2})$. Likewise, $\mathcal H_\alpha$ is bounded from $L_x^{p_1} L_y^{p_2}(\mathbb{R}^2)$ to $L_x^{q_1} L_y^{q_2}(\mathbb{R}^2)$ if and only if $I^{1,1}_{\alpha,\alpha}$ is bounded from $R_{-\pi/4}(L_x^{p_1}L_y^{p_2})$ to $R_{-\pi/4}(L_x^{q_1}L_y^{q_2})$. The conclusion now follows from Summary~\ref{sum:prd_frc_bdd}.
\end{proof}

\section{Proof of Theorem \ref{thm:sufficiency_1}}

Throughout this section $n\ge2$ and
\[
 \nu=\frac n2-\alpha .
\]
We work with the normalized forward kernel $K_\alpha$ of Subsection~\ref{subsec:oberlin-forward-cone}. For $f\in C_c^\infty(\R^{n+1})$, the function $K_\alpha*f$ is smooth. We use the Fourier transform in the last variable, with the convention
\begin{equation}\label{eq:Fourierconvention}
 \widehat f(x,\tau)=\int_\R e^{-iy\tau}f(x,y)\dd y,\qquad
 \F_y^{-1}H(x,y)=\frac1{2\pi}\int_\R e^{iy\tau}H(x,\tau)\dd\tau.
\end{equation}

\subsection{The Laplace transform of the kernel in time}
Let $\mathsf K_\nu$ denote the modified Bessel function of the second kind. For $w\ne0$ with $\operatorname{Re}w\ge0$, and $u\in\R^n\setminus\{0\}$, define
\begin{equation}\label{eq:Gdefinition}
 \mathcal G_w(u)=\pi^{-1/2}\left(\frac{w}{2|u|}\right)^{\nu}\mathsf K_\nu(w|u|),
\end{equation}
where the powers and $\mathsf K_\nu$ take their principal values. Let $\alpha>\frac{n-1}2$ and $\operatorname{Re}w>0$. The integral representation
\[
 \mathsf K_\mu(z)=\frac{\pi^{1/2}(z/2)^\mu}{\Gamma(\mu+\frac12)}\int_1^\infty e^{-zs}(s^2-1)^{\mu-\frac12}\dd s,
 \qquad \operatorname{Re}\mu>-\tfrac12,\ |\arg z|<\tfrac\pi2,
\]
see \cite[10.32.8]{DLMF}, with $\mu=-\nu$, $z=w|u|$ and $t=|u|s$, and the identity $\mathsf K_{-\nu}=\mathsf K_\nu$, give
\begin{equation}\label{eq:Laplace}
 \int_\R e^{-wt}K_\alpha(u,t)\dd t
 =\frac1{\Gamma(\alpha-\frac{n-1}2)}\int_{|u|}^\infty e^{-wt}(t^2-|u|^2)^{\alpha-\frac{n+1}2}\dd t
 =\mathcal G_w(u).
\end{equation}
The right side makes sense for all $\alpha$. We need the following bound. It also covers complex $\alpha$, which will be used only for analytic continuation.

\medskip\noindent\textbf{A uniform bound.} \emph{Let $\mathcal A$ be a compact subset of $\{\alpha\in\mathbb C:0<\operatorname{Re}\alpha<\frac{n+1}2\}$. There are $\kappa\in[0,1)$, $M\ge0$, $\eta\in(0,n]$ and $C$ such that, for all $\alpha\in\mathcal A$, all $u\ne0$, and all $w\ne0$ with $\operatorname{Re}w\ge0$,}
\begin{equation}\label{eq:Gbound}
 |\mathcal G_w(u)|\le C\left(|w|^{-\kappa}+|w|^M\right)\left(1+|u|^{\eta-n}\right).
\end{equation}

To see this, put $\mu=\operatorname{Re}\nu$, so that $\mu>-\frac12$, and $\rho=|w||u|$. For $\nu$ in a compact set and $\operatorname{Re}z\ge0$, $z\neq0$, one has
\[
 |\mathsf K_\nu(z)|\lesssim|z|^{-|\mu|}(1+|\log|z||)\quad(|z|\le1),
 \qquad
 |\mathsf K_\nu(z)|\lesssim|z|^{-1/2}\quad(|z|\ge1);
\]
see \cite[\S10.25, \S10.30, \S10.40]{DLMF}. If $\rho\le1$, then
\[
 |\mathcal G_w(u)|\lesssim(1+|\log\rho|)\times
 \begin{cases}|u|^{-2\mu},&\mu\ge0,\\ |w|^{-2|\mu|},&-\frac12<\mu<0.\end{cases}
\]
Here $-2\mu=2\operatorname{Re}\alpha-n>-n$ and $2|\mu|<1$ in the second case. The logarithm is absorbed by taking $\eta$ slightly smaller than $2\operatorname{Re}\alpha$ and $\kappa$ slightly larger than $2|\mu|$; when $|u|\ge1$ we use $|\log\rho|\le\log(1/|w|)$. If $\rho\ge1$, then
\[
 |\mathcal G_w(u)|\lesssim|w|^{\mu-\frac12}|u|^{-\mu-\frac12}.
\]
Since $\mu+\frac12>0$, the last factor is at most $1$ if $|u|\ge1$, and at most $|w|^{\mu+\frac12}$ if $|u|<1$; in the second case $|w|\ge1$. As $\mu-\frac12>-1$, this has the form \eqref{eq:Gbound}. All choices can be made uniformly on $\mathcal A$.

\begin{lemma}\label{lem:Laplace}
Let $0<\alpha<\frac{n+1}2$, $f\in C_c^\infty(\R^{n+1})$ and $x\in\R^n$. Then the function
\[
 \tau\mapsto\left(\mathcal G_{i\tau}*_x\widehat f(\cdot,\tau)\right)(x),\qquad\tau\ne0,
\]
is integrable on $\R$, and
\begin{equation}\label{eq:partialconvolution}
 (K_\alpha*f)(x,y)=\frac1{2\pi}\int_\R e^{iy\tau}\left(\mathcal G_{i\tau}*_x\widehat f(\cdot,\tau)\right)(x)\dd\tau,\qquad y\in\R .
\end{equation}
\end{lemma}

\begin{proof}
For fixed $x$, the function $\widehat f(x-u,\tau)$ vanishes for $u$ outside a compact set and is $O((1+|\tau|)^{-N})$ for every $N$, uniformly in $u$. Since $\kappa<1$ and $\eta>0$, the bound \eqref{eq:Gbound} gives the integrability.

Let $\phi\in C_c^\infty(\R)$ and $\varepsilon>0$, and put
\[
 \Psi(u,t)=\int_\R f(x-u,y-t)\phi(y)\dd y=\frac1{2\pi}\int_\R e^{-it\tau}\,\widehat f(x-u,\tau)\,\widehat\phi(-\tau)\dd\tau .
\]
Then $\Psi\in C_c^\infty(\R^{n+1})$. We claim that
\begin{equation}\label{eq:pairing}
 \ip{K_\alpha}{e^{-\varepsilon t}\Psi}
 =\frac1{2\pi}\int_\R\int_{\R^n}\mathcal G_{\varepsilon+i\tau}(u)\,\widehat f(x-u,\tau)\,\widehat\phi(-\tau)\dd u\dd\tau
\end{equation}
for $0<\operatorname{Re}\alpha<\frac{n+1}2$. If $\operatorname{Re}\alpha>\frac{n-1}2$, then $e^{-\varepsilon t}K_\alpha\in L^1(\R^{n+1})$, and \eqref{eq:pairing} follows from Fubini's theorem and \eqref{eq:Laplace}, which holds for these complex $\alpha$ as well. The left side is an entire function of $\alpha$, by the definition of $K_\alpha$. The right side is analytic for $0<\operatorname{Re}\alpha<\frac{n+1}2$, because the integrand is analytic in $\alpha$ and, by \eqref{eq:Gbound} and $|\varepsilon+i\tau|\ge\varepsilon$, it is dominated by an integrable function, uniformly for $\alpha$ in compact sets. This proves the claim.

Now let $\alpha$ be real and let $\varepsilon\to0^+$. On the left, $e^{-\varepsilon t}\Psi\to\Psi$ in $C_c^\infty(\R^{n+1})$. On the right, $\mathcal G_{\varepsilon+i\tau}(u)\to\mathcal G_{i\tau}(u)$ for $\tau\ne0$ and $u\neq0$, and by \eqref{eq:Gbound}
\[
 |\mathcal G_{\varepsilon+i\tau}(u)|\le C\left(|\tau|^{-\kappa}+(1+|\tau|)^M\right)\left(1+|u|^{\eta-n}\right),\qquad0<\varepsilon<1 ,
\]
so dominated convergence applies. Since $\ip{K_\alpha}{\Psi}=\int_\R(K_\alpha*f)(x,y)\phi(y)\dd y$, the two sides of \eqref{eq:partialconvolution} have the same integral against every $\phi$. Both are continuous in $y$, so they are equal.
\end{proof}

\subsection{The spatial kernel at unit frequency}
The kernels $\mathcal G_{\pm i}$ determine all the others by dilation. For real $\alpha$ we have $\mathcal G_{-i}=\overline{\mathcal G_i}$. For $0<|u|\le2$, the behaviour of $\mathsf K_\nu$ at the origin \cite[\S10.30]{DLMF} gives
\begin{equation}\label{eq:Kfinal}
 |\mathcal G_{\pm i}(u)|\lesssim_{n,\alpha}
 \begin{cases}
 1,&\frac n2<\alpha<\frac{n+1}{2},\\[1mm]
 1+\bigl|\log|u|\bigr|,&\alpha=\frac n2,\\[1mm]
 |u|^{2\alpha-n},&0<\alpha<\frac n2.
 \end{cases}
\end{equation}
At infinity, the expansion \cite[10.40.2]{DLMF}
\[
 \mathsf K_\nu(z)\sim\left(\frac{\pi}{2z}\right)^{1/2}e^{-z}\sum_{j\ge0}\frac{a_j(\nu)}{z^j},\qquad|\arg z|\le\tfrac{3\pi}2-\delta,
\]
applies at $z=\pm i|u|$. Since $-\nu-\frac12=\alpha-\frac{n+1}2$, it gives constants $c_j=c_j(n,\alpha)$ such that, for $|u|\ge1$,
\begin{equation}\label{asy:kernelasymptotic}
 \mathcal G_i(u)=\sum_{j=0}^{n-1}c_j\,|u|^{\alpha-\frac{n+1}2-j}e^{-i|u|}+O\!\left(|u|^{\alpha-\frac{n+1}2-n}\right).
\end{equation}

\begin{lemma}\label{lem:est_K_1}
Let $n\ge2$ and $\frac12\le\alpha<\frac{n+1}2$, and suppose that \eqref{eq:N} holds. Then
\begin{equation}\label{eq:est_K_1}
 \norm{\mathcal G_{\pm i}*g}_{L^{q_1}(\R^n)}\lesssim\norm{g}_{L^{p_1}(\R^n)},\qquad g\in C_c^\infty(\R^n).
\end{equation}
\end{lemma}

The lemma is proved in Subsection~\ref{subsec:proof_est}, after we have treated the leading term of \eqref{asy:kernelasymptotic}.

\subsection{The cutoff oscillatory terms}

Choose a real-valued smooth cutoff $\varphi$ satisfying
\begin{equation*}
 0\le\varphi(r)\le1,\qquad
 \varphi(r)=0\ \text{for }r\le1,\qquad
 \varphi(r)=1\ \text{for }r\ge2.
 \label{cut:phi}
\end{equation*}
Set
\begin{equation*}
 L_\pm(u)=\varphi(|u|)|u|^{\alpha-\frac{n+1}{2}}e^{\pm i|u|}.
 \label{cut:Ldefinition}
\end{equation*}
The cutoff removes the singularity at the origin and retains the
oscillation for large $|u|$. We will prove
\begin{equation}
 \|L_\pm*g\|_{L^{q_1}(\mathbb R^n)}
 \lesssim
 \|g\|_{L^{p_1}(\mathbb R^n)}
 \label{cut:goal}
\end{equation}
whenever
\[
a,b<\frac{n+1-2\alpha}{2n},\qquad \delta_1\ge\frac{2\alpha}{n+1}.
\]
Here $\frac12\le\alpha<\frac{n+1}2$, and the implicit constant may depend on
$n,\alpha,p_1,q_1,\varphi$, but not on $g$.

We recall the oscillatory convolution estimate in Ournycheva's Theorem~2.1, part~I(3)
\cite{Ournycheva}. For the closely related Bochner--Riesz operators of negative order see \cite{Borjeson1986,Bak,Gutierrez2000,ChoKimLeeShim2005}.
\begin{theorem}[Ournycheva {\cite[Theorem~2.1, part~I(3)]{Ournycheva}}]
Suppose that either $n=2$ and $\tfrac12<\gamma<2$, or $n>2$ and
$\tfrac n2\leq\gamma<n$. 
Define the kernel
\begin{equation*}
 H_\gamma(u)=\frac{e^{i|u|}}{|u|^{n-\gamma}},
 \label{cut:referencekernel}
\end{equation*}
and define the points
\begin{align}
A  &= \left(1,1-\frac{\gamma}{n}\right),
& A' &= \left(\frac{\gamma}{n},0\right), \notag\\
B  &= \left(1-\frac{(n-1)(n-\gamma)}{n(n+1)},
            1-\frac{\gamma}{n}\right),
& B' &= \left(\frac{\gamma}{n},
             \frac{(n-1)(n-\gamma)}{n(n+1)}\right). \notag
\end{align}
If \[(1/p,1/q) \in (A'B'BA)\cup(A'A)\cup(BB'),\]
where $(A'B'BA)$ denotes the interior of the quadrilateral with the
indicated vertices, and $(A'A)$ and $(BB')$ denote the open segments
joining their respective endpoints, then
\[
\norm{H_\gamma * f}_{L^q(\mathbb R^n)}\lesssim\norm{f}_{L^p(\mathbb R^n)}.
\]
\end{theorem}

\medskip\noindent\textbf{Step 1: the critical segment.} We first prove \eqref{cut:goal} when
\[
a,b<\frac{n+1-2\alpha}{2n},\qquad \delta_1=\frac{2\alpha}{n+1}.
\]

Choose $\gamma=\alpha+\frac{n-1}{2}$. Then
\begin{align*}
 H_\gamma(u)=\frac{e^{i|u|}}{|u|^{\frac{n+1}{2}-\alpha}}
 =|u|^{\alpha-\frac{n+1}{2}}e^{i|u|}
 =:H_+(u).
\end{align*}
The theorem applies when $n=2$ and $1/2<\gamma<2$, or when
$n>2$ and $n/2\le\gamma<n$. Since $\frac12\le\alpha<\frac{n+1}2$, we have $\frac n2\le\gamma<n$, so these hypotheses are satisfied. In Ournycheva's coordinates $(1/p,1/q)$, the theorem gives
boundedness on the open segment joining $B$ and $B^\prime$.
Under the change of coordinates $(a,b)=(1-1/p,1/q)$, the endpoints become
\begin{align*}
\left(
 \frac{(n-1)(n+1-2\alpha)}{2n(n+1)},
 \ \frac{n+1-2\alpha}{2n}
 \right),\qquad
 \left(
 \frac{n+1-2\alpha}{2n},
 \ \frac{(n-1)(n+1-2\alpha)}{2n(n+1)}
 \right).
\end{align*}
It follows that 
\begin{equation}
 \|H_+*g\|_{L^{q_1}(\mathbb R^n)}
 \lesssim
 \|g\|_{L^{p_1}(\mathbb R^n)}
 \label{cut:fullcriticalplus}\qquad \text{if }
 a+b=1-\frac{2\alpha}{n+1},
 \ \text{and }
 a,b<\frac{n+1-2\alpha}{2n}.
\end{equation}

For the opposite phase, put
 $H_-(u)=\overline{H_+(u)}$.
For Schwartz functions $g$, complex conjugation gives
\begin{align}
 \|H_-*g\|_{L^{q_1}}
 =\|H_+*\overline g\|_{L^{q_1}}
 \lesssim\|\overline g\|_{L^{p_1}}
 =\|g\|_{L^{p_1}}.
 \label{cut:conjugatenorm}
\end{align}
The estimate on the critical segment therefore holds for both signs.

Young's convolution inequality has the form
\begin{equation*}
 \|h*g\|_{L^{q_1}}
 \le\|h\|_{L^m}\|g\|_{L^{p_1}},
 \qquad
 1+\frac1{q_1}=\frac1{p_1}+\frac1m.
 \label{cut:Young}
\end{equation*}
In our coordinates, the required kernel exponent is $m=1/(1-\delta_1)$.

Define
\begin{equation*}
 Q_\pm(u)=(1-\varphi(|u|))H_\pm(u).
 \label{cut:Qdefinition}
\end{equation*}
Then $Q_\pm$ is supported in $|u|\le2$, and
\begin{equation}
 L_\pm=H_\pm-Q_\pm.
 \label{cut:localdecomposition}
\end{equation}
The phase has modulus one, so
\begin{equation*}
 |Q_\pm(u)|
 =(1-\varphi(|u|))|u|^{\alpha-\frac{n+1}{2}}
 \le\mathbf{1}_{\{|u|\le2\}}|u|^{\alpha-\frac{n+1}{2}}.
 \label{cut:Qpointwise}
\end{equation*}
Polar coordinates give
\begin{align*}
 \int_{\mathbb R^n}|Q_\pm(u)|^{1/(1-\delta_1)}\,du
 \le\int_{|u|\le2}|u|^{\frac{2\alpha-n-1}{2(1-\delta_1)}}\,du
 =\sigma_{n-1}\int_0^2r^{n-1+\frac{2\alpha-n-1}{2(1-\delta_1)}}\,dr.
\end{align*}
The radial integral converges if and only if $\delta_1<\frac{n-1+2\alpha}{2n}$. This condition holds on the critical segment, where $\delta_1=2\alpha/(n+1)$.

Therefore $Q_\pm\in L^{1/(1-\delta_1)}(\mathbb R^n)$ on the critical segment.
Young's inequality, \eqref{cut:fullcriticalplus}, \eqref{cut:conjugatenorm} and \eqref{cut:localdecomposition} now yield
\begin{align*}
 \|L_\pm*g\|_{L^{q_1}}
 \le\|H_\pm*g\|_{L^{q_1}}
      +\|Q_\pm*g\|_{L^{q_1}}
 \lesssim\|g\|_{L^{p_1}}.
\label{cut:finalcritical}
\end{align*}
Thus the estimate for the full kernels also holds for the cutoff kernels
throughout the open critical segment.

\medskip\noindent\textbf{Step 2: Young's inequality.} We next prove \eqref{cut:goal} when
\[
a,b<\frac{n+1-2\alpha}{2n},\qquad \delta_1>\frac{n-1+2\alpha}{2n}.
\]

Because $\varphi(r)=0$ for $r\le1$, the cutoff kernel has no local
singularity. Since $|e^{\pm ir}|=1$, we obtain
\begin{align*}
 \int_{\mathbb R^n}|L_\pm(u)|^{1/(1-\delta_1)}\,du
 =\sigma_{n-1}\int_1^\infty
   \varphi(r)^{1/(1-\delta_1)}r^{n-1+\frac{2\alpha-n-1}{2(1-\delta_1)}}\,dr
 \le\sigma_{n-1}\int_1^\infty r^{n-1+\frac{2\alpha-n-1}{2(1-\delta_1)}}\,dr,
\end{align*}
where the radial integral converges when
$\delta_1>\frac{n-1+2\alpha}{2n}$. Thus Young's inequality gives \eqref{cut:goal}. At $\delta_1=\frac{n-1+2\alpha}{2n}$, the identity $\varphi=1$ for $r\ge2$ implies that the kernel fails to belong to
$L^{1/(1-\delta_1)}$.

\medskip\noindent\textbf{Step 3: interpolation.} We interpolate between the first two estimates to prove \eqref{cut:goal} when
\[
a,b<\frac{n+1-2\alpha}{2n},\qquad \frac{2\alpha}{n+1}<\delta_1\le\frac{n-1+2\alpha}{2n}.
\]

Put
\begin{equation*}
 k=\frac{n+1-2\alpha}{2n},
 \qquad
 C=1-\frac{2\alpha}{n+1},\qquad
 D=2k-1+\delta_1,
 \qquad
 \omega=\frac{k-a}{D}.
 \label{cut:kC}
\end{equation*}
We have $k<C<2k$, $a,b<k$, and $1-C<\delta_1=1-a-b\le1-k$.
Therefore, 
\begin{align*}
0<\omega<1, \qquad 
 1-\omega=\frac{k-b}{D}.
\end{align*}
Thus the target coordinates satisfy
\begin{align*}
 k-\omega D=a,
 \qquad k-(1-\omega)D=b.
 \label{cut:recoverb}
\end{align*}
Parametrize the affine line by $s$:
\begin{equation*}
 a(s)=k-\omega s,
 \qquad
 b(s)=k-(1-\omega)s.
 \label{cut:affineline}
\end{equation*}
Then
\begin{align*}
 a(D)=a,\qquad b(D)=b,\qquad
 a(s)+b(s)=2k-s.
\end{align*}

Choose the parameter
\begin{equation*}
 s_C=2k-C=\frac{n+1-2\alpha}{n(n+1)}.
 \label{cut:sC}
\end{equation*}
The corresponding point lies on the critical segment. Indeed, its coordinate sum is
\begin{align*}
 a(s_C)+b(s_C)
 =2k-(2k-C)=C.
 \label{cut:criticalpointsumsecond}
\end{align*}
The target condition $1-C<\delta_1\le1-k$ gives
\begin{equation*}
 0<s_C=2k-C\le D=2k-1+\delta_1\le k.
 \label{cut:parameterorderfirst}
\end{equation*}
Write $a_C=a(s_C)$ and $b_C=b(s_C)$. Because $s_C\le D$ and
$\omega,1-\omega>0$,
\begin{align*}
 a_C
 &=k-\omega s_C
 \ge k-\omega D=a>0,
 \label{cut:aCpositive}\\
 b_C
 &=k-(1-\omega)s_C
 \ge k-(1-\omega)D=b>0.
\end{align*}
Moreover, $s_C>0$ implies
\begin{equation}
 a_C<k,\qquad b_C<k.
 \label{cut:criticalstrict}
\end{equation}
Thus $(a_C,b_C)$ lies in the open critical segment.

To obtain a point where Young's inequality applies, choose $s_Y$ so that
\begin{equation*}
 k<s_Y<\min\left\{\frac{k}{\omega},\frac{k}{1-\omega}\right\}.
 \label{cut:sYchoice}
\end{equation*}
These inequalities imply
\begin{align*}
 s_Y<\frac{k}{\omega}
 &\quad\Longrightarrow\quad
 \omega s_Y<k
 \quad\Longrightarrow\quad
 a_Y=k-\omega s_Y>0,
\\
 s_Y<\frac{k}{1-\omega}
 &\quad\Longrightarrow\quad
 (1-\omega)s_Y<k
 \quad\Longrightarrow\quad
 b_Y=k-(1-\omega)s_Y>0,
\end{align*}
where we set $a_Y=a(s_Y)$ and $b_Y=b(s_Y)$. Since $s_Y>0$, both coordinates are also strictly less than $k$.
The corresponding spatial gain satisfies
\begin{align*}
 \delta_{1,Y}:=1-a_Y-b_Y
 =1-2k+s_Y>1-2k+k=1-k.
\end{align*}
Therefore $(a_Y,b_Y)$ lies in the region covered by Young's inequality.

Define the auxiliary exponents by
\begin{equation*}
 \frac1{p_C}=1-a_C,\qquad \frac1{q_C}=b_C,
 \qquad
 \frac1{p_Y}=1-a_Y,\qquad \frac1{q_Y}=b_Y.
 \label{cut:endpointexponents}
\end{equation*}
Both auxiliary estimates concern the same linear convolution operator
$g\mapsto L_\pm*g$:
\begin{align*}
 \|L_\pm*g\|_{L^{q_C}}
 &\le M_C\|g\|_{L^{p_C}},
 \\
 \|L_\pm*g\|_{L^{q_Y}}
 &\le M_Y\|g\|_{L^{p_Y}},
\end{align*}
where $M_C,M_Y$ are finite and independent of $g$.
Define
\begin{equation}
 \vartheta=\frac{D-s_C}{s_Y-s_C}.
 \label{cut:theta}
\end{equation}
Then $0\le\vartheta<1$. The reciprocal input and output exponents satisfy
\begin{align*}
 \frac1{p_1}
&=\frac{1-\vartheta}{p_C}+\frac{\vartheta}{p_Y}.\\
\frac1{q_1}
 &=\frac{1-\vartheta}{q_C}+\frac{\vartheta}{q_Y}.
\end{align*}
Riesz--Thorin
interpolation yields
\begin{equation*}
 \|L_\pm*g\|_{L^{q_1}}
 \le M_C^{1-\vartheta}M_Y^\vartheta\|g\|_{L^{p_1}}
 \lesssim\|g\|_{L^{p_1}}.
 \label{cut:interpolatedbound}
\end{equation*}

\subsection{Proof of Lemma \ref{lem:est_K_1}}\label{subsec:proof_est}

By complex conjugation it is enough to consider $\mathcal G_i$. By \eqref{eq:N} and \eqref{eq:spatial-gain}, $a,b<\frac{n+1-2\alpha}{2n}$ and $\delta_1\ge\frac{2\alpha}{n+1}$, so \eqref{cut:goal} is available. Put $s=1/(1-\delta_1)$, so that $1\le s<\infty$ and, by Young's inequality, convolution with a function in $L^s(\R^n)$ maps $L^{p_1}(\R^n)$ to $L^{q_1}(\R^n)$. Let $\varphi$ be the cutoff of the previous subsection and write
\[
 \mathcal G_i=J+\sum_{j=0}^{n-1}c_jL^{(j)}+\mathcal E,
\]
where
\[
 J=(1-\varphi(|u|))\,\mathcal G_i,\qquad
 L^{(j)}(u)=\varphi(|u|)\,|u|^{\alpha-\frac{n+1}2-j}e^{-i|u|},
\]
and $\mathcal E$ is defined by this identity.

\medskip\noindent\textbf{The remainder.} The function $\mathcal E$ vanishes for $|u|\le1$ and, by \eqref{asy:kernelasymptotic}, is $O(|u|^{\alpha-\frac{n+1}2-n})$ for $|u|\ge1$. Since $\alpha<\frac{n+1}2$, it belongs to $L^1\cap L^\infty$, and therefore to $L^s$.

\medskip\noindent\textbf{The leading term.} We have $L^{(0)}=L_-$, and \eqref{cut:goal} applies.

\medskip\noindent\textbf{The lower-order terms.} Let $1\le j\le n-1$. Choose a smooth function $\widetilde\varphi$ on $[0,\infty)$ that vanishes on $[0,\frac12]$ and equals $1$ on $[1,\infty)$, and put $h_j(u)=\widetilde\varphi(|u|)|u|^{-j}$. Then $L^{(j)}=h_jL_-$. We claim that
\[
 h_j(u)=\int_{\R^n}e^{iu\cdot\xi}m_j(\xi)\dd\xi\qquad\text{with }m_j\in L^1(\R^n).
\]
Indeed, a smooth dyadic partition of unity gives $h_j=\sum_{k\ge0}2^{-jk}\psi_k(2^{-k}\,\cdot)$, where the functions $\psi_k$ are bounded in $C_c^\infty(\R^n)$ and supported in a fixed ball. The inverse Fourier transforms of the functions $\psi_k(2^{-k}\,\cdot)$ are bounded in $L^1$, uniformly in $k$, and $\sum_k2^{-jk}<\infty$ because $j\ge1$. Consequently,
\[
 (L^{(j)}*g)(x)=\int_{\R^n}m_j(\xi)\,e^{ix\cdot\xi}\left(L_-*\bigl(e^{-i(\cdot)\cdot\xi}g\bigr)\right)(x)\dd\xi .
\]
Multiplication by $e^{\pm ix\cdot\xi}$ preserves all $L^p$ norms, so Minkowski's integral inequality and \eqref{cut:goal} give
\[
 \norm{L^{(j)}*g}_{L^{q_1}}\le\norm{m_j}_{L^1}\norm{L_-}_{L^{p_1}\to L^{q_1}}\norm{g}_{L^{p_1}},
\]
where $\norm{L_-}_{L^{p_1}\to L^{q_1}}$ denotes the norm of convolution with $L_-$.

\medskip\noindent\textbf{The local part.} The function $J$ is supported in $|u|\le2$, and we use \eqref{eq:Kfinal}. If $\alpha>\frac n2$, then $J$ is bounded, and if $\alpha=\frac n2$, it is $O(1+|\log|u||)$. In both cases $J\in L^s$. Let $\alpha<\frac n2$. Then $|J(u)|\lesssim|u|^{2\alpha-n}$, and
\[
 \int_{|u|\le2}|u|^{(2\alpha-n)s}\dd u<\infty
 \iff(n-2\alpha)s<n
 \iff n\delta_1<2\alpha .
\]
By \eqref{eq:N}, $n\delta_1=2\alpha-\delta_2\le2\alpha$. So $J\in L^s$ unless $n\delta_1=2\alpha$. In that case $0<2\alpha<n$ and $\frac1{p_1}-\frac1{q_1}=\frac{2\alpha}n$, and the Hardy--Littlewood--Sobolev inequality of order $2\alpha$ on $\R^n$ applies. This completes the proof of the lemma.

\subsection{Dilation, and the factor $|\tau|^{-\delta_2}$}

Let $\tau\ne0$, $\ell=|\tau|$ and $\sigma=\sgn\tau$. From \eqref{eq:Gdefinition},
\[
 \mathcal G_{i\tau}(u)=\ell^{2\nu}\,\mathcal G_{i\sigma}(\ell u)=\ell^{n-2\alpha}\,\mathcal G_{i\sigma}(\ell u).
\]
Put $g_\ell(v)=g(v/\ell)$. A change of variables gives
\[
 (\mathcal G_{i\tau}*g)(x)=\ell^{-2\alpha}(\mathcal G_{i\sigma}*g_\ell)(\ell x),
\]
and $\norm{g_\ell}_{p_1}=\ell^{n/p_1}\norm{g}_{p_1}$. By Lemma~\ref{lem:est_K_1},
\begin{align}
 \norm{\mathcal G_{i\tau}*g}_{q_1}
 &=\ell^{-2\alpha-n/q_1}\norm{\mathcal G_{i\sigma}*g_\ell}_{q_1}
 \lesssim\ell^{-2\alpha-n/q_1}\norm{g_\ell}_{p_1}\notag\\
 &=\ell^{-2\alpha+n\delta_1}\norm{g}_{p_1}
 =|\tau|^{-\delta_2}\norm{g}_{p_1}.
 \label{eq:Ktaubound}
\end{align}
The last equality uses $2\alpha=n\delta_1+\delta_2$. The constant does not depend on $\tau$.

\subsection{The vector-valued spatial estimate}

\begin{lemma}\label{lem:vector}
Let \(V_\tau:L^p(\R^n)\to L^q(\R^n)\) be a measurable family
with uniformly bounded operator norms. If $1<p\le2\le q<\infty$,
then
\begin{equation*}
 \norm{V_\tau F(\cdot,\tau)}_{L_x^qL_\tau^2}
 \lesssim
 \norm{F}_{L_x^pL_\tau^2}.
 \label{eq:vectorlemma}
\end{equation*}
\end{lemma}

\begin{proof}
Put $U(x,\tau)=V_\tau F(\cdot,\tau)(x)$. Since $q/2\ge1$, Minkowski's integral inequality and the uniform operator bound give

\begin{align*}
\lVert U\rVert_{L_x^qL_\tau^2}^2
&=
\left[
  \int_{\mathbb{R}^n}
  \left(
    \int_{\mathbb{R}} |U(x,\tau)|^2\,d\tau
  \right)^{q/2}
  \,dx
\right]^{2/q}
\\
&\le
\int_{\mathbb{R}}
  \lVert U(\cdot,\tau)\rVert_{L_x^q}^2
\,d\tau
\\
&\le
C^2 \int_{\mathbb{R}}
  \lVert F(\cdot,\tau)\rVert_{L_x^p}^2
\,d\tau
\\
&\le
C^2 \lVert F\rVert_{L_x^p(L_\tau^2)}^2.
\end{align*}
The last step is Minkowski's integral inequality again, and uses $p\le2$.
Taking square roots proves the result.
 
\end{proof}

Under \eqref{eq:N}, $a,b<\frac{n+1-2\alpha}{2n}\le\frac12$ because $\alpha\ge\frac12$. Thus $p_1<2<q_1$. Set
\begin{equation*}
 V_\tau h=|\tau|^{\delta_2}\mathcal G_{i\tau}* h\quad(\tau\ne0),\qquad V_0=0.
\end{equation*}
Equation \eqref{eq:Ktaubound} gives a uniform scalar bound. The value at zero
does not affect any Lebesgue norm or integral in $\tau$. Define
\begin{equation*}
 (\cV F)(x,\tau)=|\tau|^{\delta_2}
                  (\mathcal G_{i\tau}*_x F(\cdot,\tau))(x).
\end{equation*}
Then Lemma \ref{lem:vector} yields
\begin{equation}\label{eq:vector-bound}
 \norm{\cV F}_{L_x^{q_1}L_\tau^2}
 \lesssim\norm{F}_{L_x^{p_1}L_\tau^2}.
\end{equation}

\subsection{Splitting the temporal gain around $L^2$}

Define
\begin{equation*}
 \rho_{\rm in}=\frac1{p_2}-\frac12,\qquad
 \rho_{\rm out}=\frac12-\frac1{q_2}.
\end{equation*}
Since $1<p_2\le2\le q_2<\infty$, 
\begin{equation*}
 0\le\rho_{\rm in},\rho_{\rm out}<\frac12,
 \qquad
 \rho_{\rm in}+\rho_{\rm out}
 =\frac1{p_2}-\frac1{q_2}=\delta_2.
\end{equation*}
With our one-dimensional Fourier transform convention, Plancherel's identity reads
\begin{equation*}\label{eq:Plancherel}
 \norm{\widehat{h}}_{L^2}=\sqrt{2\pi}\norm{h}_{L^2},\qquad
 \norm{\F^{-1}H}_{L^2}=(2\pi)^{-1/2}\norm{H}_{L^2}.
\end{equation*} 

For $p_2<2$,
\begin{equation*}
 \frac1{p_2}-\rho_{\rm in}
 =\frac1{p_2}-\left(\frac1{p_2}-\frac12\right)=\frac12.
\end{equation*}
Thus HLS gives $I_{\rho_{\rm in}}:L^{p_2}\to L^2$. For $0<\rho<1$ we have $\widehat{I_\rho h}=c_\rho|\tau|^{-\rho}\widehat h$ with a constant $c_\rho>0$, so Plancherel's identity yields
\begin{align}
 \norm{|\tau|^{-\rho_{\rm in}}\widehat h}_{L_\tau^2}
 =c_{\rho_{\rm in}}^{-1}\norm{\widehat{I_{\rho_{\rm in}}h}}_2=\sqrt{2\pi}\,c_{\rho_{\rm in}}^{-1}\norm{I_{\rho_{\rm in}}h}_2
 \lesssim\norm{h}_{p_2}.\label{eq:inputFourier}
\end{align}
If $p_2=2$, the order is zero and the same estimate follows directly from Plancherel's identity.

For $q_2>2$, put $h=\F^{-1}H$. Then
\begin{equation*}
 \frac12-\rho_{\rm out}
 =\frac12-\left(\frac12-\frac1{q_2}\right)=\frac1{q_2}.
\end{equation*}
Thus HLS gives $I_{\rho_{\rm out}}:L^2\to L^{q_2}$. Hence
\begin{align}
 \F^{-1}(|\tau|^{-\rho_{\rm out}}H)
 &=\F^{-1}(|\tau|^{-\rho_{\rm out}}\widehat h)=c_{\rho_{\rm out}}^{-1}I_{\rho_{\rm out}}h,\notag\\
 \norm{\F^{-1}(|\tau|^{-\rho_{\rm out}}H)}_{q_2}=c_{\rho_{\rm out}}^{-1}\norm{I_{\rho_{\rm out}}h}_{q_2}
 &\lesssim\norm{h}_2
 =(2\pi)^{-1/2}\norm{H}_2.\label{eq:outputFourier}
\end{align}
For $q_2=2$, this is Plancherel's identity for the inverse Fourier transform.

\subsection{Conclusion of the proof}
Let $f\in C_c^\infty(\R^{n+1})$. By Lemma~\ref{lem:Laplace}, $\widehat{K_\alpha*f}(x,\tau)=(\mathcal G_{i\tau}*_x\widehat f(\cdot,\tau))(x)$, in the sense that $(K_\alpha*f)(x,\cdot)$ is the inverse Fourier transform of this integrable function. Set
\begin{equation*}
 F(x,\tau)=|\tau|^{-\rho_{\rm in}}\widehat f(x,\tau).
\end{equation*}
By the definition of $\cV$, for $\tau\ne0$,
\begin{align*}
 (\cV F)(x,\tau)
 &=|\tau|^{\delta_2}\int_{\R^n}
       \mathcal G_{i\tau}(x-z)|\tau|^{-\rho_{\rm in}}\widehat f(z,\tau)\dd z\\
 &=|\tau|^{\delta_2-\rho_{\rm in}}
       (\mathcal G_{i\tau}*_x\widehat f(\cdot,\tau))(x)\\
 &=|\tau|^{\rho_{\rm out}}\widehat{K_\alpha*f}(x,\tau).
\end{align*}
The frequency factors are independent of the spatial integration variable
$z$ and may therefore be taken outside the convolution. Hence
\begin{equation*}\label{eq:factorization}
 \widehat{K_\alpha*f}=|\tau|^{-\rho_{\rm out}}\cV F,\qquad
 (K_\alpha*f)(x,y)=\F_y^{-1}[|\tau|^{-\rho_{\rm out}}\cV F(x,\tau)](y).
\end{equation*}

Apply \eqref{eq:outputFourier} at each fixed $x$:
\begin{equation*}
 \left(\int_\R|(K_\alpha*f)(x,y)|^{q_2}\dd y\right)^{1/q_2}
 \lesssim \left(\int_\R|\cV F(x,\tau)|^2\dd\tau\right)^{1/2}.
\end{equation*}
Raising both sides to the power $q_1$, integrating in $x$, and taking the $q_1$-th root gives
\begin{align}
&\int_{\R^n}\left(\int_\R|(K_\alpha*f)(x,y)|^{q_2}\dd y\right)^{q_1/q_2}\dd x\qquad\lesssim \int_{\R^n}
           \left(\int_\R|\cV F(x,\tau)|^2\dd\tau\right)^{q_1/2}\dd x,\notag\\
& \norm{K_\alpha*f}_{L_x^{q_1}(L_y^{q_2})}
 \lesssim \norm{\cV F}_{L_x^{q_1}(L_\tau^2)}.\label{out_bound}
\end{align}
Finally, \eqref{eq:inputFourier} at each fixed $x$ gives
\begin{equation*}
 \left(\int_\R|F(x,\tau)|^2\dd\tau\right)^{1/2}=\left(\int_\R||\tau|^{-\rho_{\rm in}}\widehat f(x,\tau)|^2\dd\tau\right)^{1/2}
 \lesssim\left(\int_\R|f(x,y)|^{p_2}\dd y\right)^{1/p_2}.
\end{equation*}
Raising both sides to the power $p_1$, integrating in $x$, and taking the $p_1$-th root gives
\begin{align}
 &\int_{\R^n}\left(\int_\R|F(x,\tau)|^2\dd\tau\right)^{p_1/2}\dd x\lesssim \int_{\R^n}
           \left(\int_\R|f(x,y)|^{p_2}\dd y\right)^{p_1/p_2}\dd x,\notag\\
 &\norm{F}_{L_x^{p_1}L_\tau^2}
 \lesssim \norm{f}_{L_x^{p_1}L_y^{p_2}}.\label{eq:in_bound}
\end{align}
Combining \eqref{eq:vector-bound}, \eqref{out_bound}, and \eqref{eq:in_bound} gives
\begin{align*}
 \norm{K_\alpha*f}_{L_x^{q_1}L_y^{q_2}}
\lesssim\norm{f}_{L_x^{p_1}L_y^{p_2}}.
 \label{eq:Fouriermixed}
\end{align*}
This is \eqref{eq:Kalpha_mixed} for $f\in C_c^\infty(\R^{n+1})$. Since $C_c^\infty(\R^{n+1})$ is dense in $L_x^{p_1}L_y^{p_2}$, the operator has a unique bounded extension.

Let now $\alpha>\frac{n-1}2$. Then $K_\alpha\ge0$ is locally integrable, and it remains to see that \eqref{eq:bdd_xy} holds for the integral operator $\widetilde I_\alpha=\Gamma(\alpha-\frac{n-1}2)\,K_\alpha*$. By positivity we may take $f\ge0$. If $f$ is bounded with compact support, let $f_j\ge0$ be mollifications of $f$. Then $f_j\to f$ in $L_x^{p_1}L_y^{p_2}$ and, along a subsequence, almost everywhere. Fatou's lemma, applied first to the convolution integral and then to the norm, gives \eqref{eq:bdd_xy} for $f$. The general case follows by monotone convergence. This completes the proof of Theorem~\ref{thm:sufficiency_1}.

\section{Proof of Theorem \ref{thm:sufficiency_2}}

\begin{proof}[Proof of Theorem~\ref{thm:sufficiency_2}]
We follow the arguments in \cite[Theorems~2.12(i) and~2.14(i)]{ShXY}.
By positivity of the kernel, it suffices to consider $f\geq 0$. Set
\[
G(x)=\|f(x,\cdot)\|_{L_y^{p_2}(\mathbb R)}.
\]
We first show that, for almost every $x\in\mathbb R^n$,
\begin{align}
\|\widetilde I_\alpha f(x,\cdot)\|_{L_y^{q_2}(\mathbb R)}
&\lesssim
\int_{\mathbb R^n}|u|^{n\delta_1-n}G(x-u)\,du.
\label{eq:thm3-spatial-bound}
\end{align}
Recall that $n\delta_1+\delta_2=2\alpha$.

\smallskip
\noindent
\emph{Case 1: $0<\delta_2\leq \alpha-\frac{n-1}{2}$.}
Let $r=|u|$.
For $t>r>0$, the scaling identity gives
\begin{align}
(t^2-r^2)^{\alpha-\frac{n+1}{2}}
&=(t+r)^{n\delta_1-n}(t-r)^{\delta_2-1}
  \left(\frac{t-r}{t+r}\right)^{\alpha-\frac{n-1}{2}-\delta_2} \notag\\
&\leq r^{n\delta_1-n}(t-r)^{\delta_2-1}.
\label{eq:thm3-kernel-bound}
\end{align}
Indeed, the ratio $(t-r)/(t+r)$ is at most one, and
$n\delta_1-n<0$.
Applying \eqref{eq:thm3-kernel-bound} and substituting $s=t-|u|$,
we obtain
\begin{align}
\widetilde I_\alpha f(x,y)
&=\int_{\mathbb R^n}\int_{|u|}^{\infty}
  (t^2-|u|^2)^{\alpha-\frac{n+1}{2}}
  f(x-u,y-t)\,dt\,du \notag\\
&\leq \int_{\mathbb R^n}|u|^{n\delta_1-n}
  \int_0^\infty s^{\delta_2-1}
  f(x-u,y-|u|-s)\,ds\,du \notag\\
&\leq \int_{\mathbb R^n}|u|^{n\delta_1-n}
  \bigl[I^{(1)}_{\delta_2}(f(x-u,\cdot))\bigr](y-|u|)\,du.
\notag
\end{align}
For fixed $x$, take the $L_y^{q_2}$-norm. Minkowski's integral
inequality and translation invariance in $y$ give the first inequality
below. The second follows from the one-dimensional
Hardy--Littlewood--Sobolev inequality, since
$1<p_2<q_2<\infty$ and $1/q_2=1/p_2-\delta_2$:
\begin{align}
\|\widetilde I_\alpha f(x,\cdot)\|_{L_y^{q_2}}
&\leq \int_{\mathbb R^n}|u|^{n\delta_1-n}
  \|I^{(1)}_{\delta_2}(f(x-u,\cdot))\|_{L_y^{q_2}}\,du
  \notag\\
&\lesssim \int_{\mathbb R^n}|u|^{n\delta_1-n}
  \|f(x-u,\cdot)\|_{L_y^{p_2}}\,du \notag\\
&=\int_{\mathbb R^n}|u|^{n\delta_1-n}G(x-u)\,du.
\notag
\end{align}
This proves \eqref{eq:thm3-spatial-bound} when $\delta_2>0$.

\smallskip
\noindent
\emph{Case 2: $\delta_2=0$.}
Here $q_2=p_2$ and $2\alpha=n\delta_1<n$. We integrate the
original kernel in $t$. For $r=|u|>0$, the substitution $t=rv$ gives
\begin{align}
\int_r^\infty(t^2-r^2)^{\alpha-\frac{n+1}{2}}\,dt
&=r^{2\alpha-n}
  \int_1^\infty(v^2-1)^{\alpha-\frac{n+1}{2}}\,dv \notag\\
&\approx r^{n\delta_1-n}.
\notag
\end{align}
The integral converges at $v=1$ because
$\alpha-\frac{n+1}{2}>-1$, and at infinity because
$2\alpha-n-1<-1$. By Minkowski's integral inequality and
translation invariance in $y$,
\begin{align}
\|\widetilde I_\alpha f(x,\cdot)\|_{L_y^{p_2}}
&\leq \int_{\mathbb R^n}\int_{|u|}^\infty
  (t^2-|u|^2)^{\alpha-\frac{n+1}{2}}
  \|f(x-u,\cdot)\|_{L_y^{p_2}}\,dt\,du \notag\\
&\approx\int_{\mathbb R^n}
  |u|^{n\delta_1-n}G(x-u)\,du.
\notag
\end{align}
Thus \eqref{eq:thm3-spatial-bound} holds in both cases.

Finally, take the $L_x^{q_1}$-norm in
\eqref{eq:thm3-spatial-bound}. Its right-hand side is, up to
normalization, the Riesz potential of $G$ of order $n\delta_1$. The scaling identity gives $n\delta_1=2\alpha-\delta_2\ge\alpha+\frac{n-1}2>0$.
Since $0<n\delta_1<n$ and $1/q_1=1/p_1-\delta_1$, the
Hardy--Littlewood--Sobolev inequality on $\mathbb R^n$ yields
\begin{align}
\|\widetilde I_\alpha f\|_{L_x^{q_1}L_y^{q_2}}
&\lesssim \|G\|_{L^{p_1}(\mathbb R^n)}
 = \|f\|_{L_x^{p_1}L_y^{p_2}}. \notag
\end{align}
This proves Theorem~\ref{thm:sufficiency_2}.
\end{proof}

\section{Proof of Theorem \ref{thm:main}}

\subsection{Proof of sufficiency}
If $\delta_2\ge1/2$, then $c,d\le1/2$. Consequently, $p_2\le2\le q_2$,
and Theorem \ref{thm:sufficiency_1} applies. If $\delta_2\le\alpha-\frac{n-1}{2}$, Theorem \ref{thm:sufficiency_2} gives the desired estimate.
It remains to consider $\alpha-\frac{n-1}{2}<\delta_2<\frac12$. This interval is nonempty only if $\alpha<\frac n2$. The interpolation argument below uses \eqref{eq:S}.

Define
\begin{equation*}
 \eta=\frac{n+1-2\alpha-2nb}{2(1-\delta_2)},\qquad \zeta=\frac{c}{1-\delta_2}.
\end{equation*}
Because $c,d>0$ and $c+d=1-\delta_2$, we have $0<c<1-\delta_2$ and hence $0<\zeta<1$.
Similarly, $a,b<\frac{n+1-2\alpha}{2n}$ and the scaling identity give
\begin{align*}
 \frac{n+1}{2}-\alpha-na&>0,\qquad \frac{n+1}{2}-\alpha-nb>0,\\
 \left(\frac{n+1}{2}-\alpha-na\right)+\left(\frac{n+1}{2}-\alpha-nb\right)&=n+1-2\alpha-n(a+b)=1-2\alpha+n\delta_1=1-\delta_2.
\end{align*}
Thus $0<\frac{n+1}{2}-\alpha-nb<1-\delta_2$, so $0<\eta<1$. 
Keeping $\eta,\zeta$ fixed, set
\begin{equation}\label{eq:affinepath}
\begin{aligned}
    &a(s)=\frac{n+1-2\alpha-2(1-\eta)s}{2n}=1-\frac{1}{p_1(s)},\quad
 &b(s)=\frac{n+1-2\alpha-2\eta s}{2n}=\frac{1}{q_1(s)},\\
 &c(s)=\zeta s=1-\frac{1}{p_2(s)},  &d(s)=(1-\zeta)s=\frac{1}{q_2(s)}.
\end{aligned}
\end{equation}
At $s=1-\delta_2$, the path passes through the prescribed coordinates:
\begin{align*}
 a(1-\delta_2)&=\frac{(n+1-2\alpha)-(n+1-2\alpha-2na)}{2n}=a, &
 b(1-\delta_2)&=\frac{(n+1-2\alpha)-(n+1-2\alpha-2nb)}{2n}=b,\\
 c(1-\delta_2)&=\zeta(1-\delta_2)=c, &d(1-\delta_2)&=(1-\zeta)(1-\delta_2)=d.
\end{align*}
Along the path, the sums of the spatial and temporal coordinates satisfy
\begin{align*}
 1-\delta_1(s)&=a(s)+b(s)
 =\frac{n+1-2\alpha-[(1-\eta)+\eta]s}{n}=\frac{n+1-2\alpha-s}{n},\\
 1-\delta_2(s)&=c(s)+d(s)=[\zeta+(1-\zeta)]s=s,\\
 n\delta_1(s)+\delta_2(s)&=2\alpha-1+s+1-s=2\alpha.\label{eq:pathscaling}
\end{align*}
Thus the scaling identity $n\delta_1(s)+\delta_2(s)=2\alpha$ holds along the entire path, where $\delta_1(s)=1-a(s)-b(s)$ and $\delta_2(s)=1-c(s)-d(s)$.

The endpoint gains $\delta_{2,F}=1/2$ and $\delta_{2,E}=\alpha-\frac{n-1}{2}$ correspond to the parameter values $s=F=1/2$ and $s=E=\frac{n+1}{2}-\alpha$, respectively.
Substitution in \eqref{eq:affinepath} gives
\begin{center}
\renewcommand{\arraystretch}{1.7}
\begin{tabular}{c cc}
\toprule
Coordinate & Fourier endpoint $F$ & Direct endpoint $E$\\
\midrule
$a(s)$ & $a_F=\displaystyle\frac{n-2\alpha+\eta}{2n}$
    & $a_E=\displaystyle\frac{\eta(n+1-2\alpha)}{2n}$\\
$b(s)$ & $b_F=\displaystyle\frac{n+1-2\alpha-\eta}{2n}$
    & $b_E=\displaystyle\frac{(1-\eta)(n+1-2\alpha)}{2n}$\\
$c(s)$ & $c_F=\zeta/2$ & $c_E=\zeta\left(\frac{n+1}{2}-\alpha\right)$\\
$d(s)$ & $d_F=(1-\zeta)/2$ & $d_E=(1-\zeta)\left(\frac{n+1}{2}-\alpha\right)$\\
\bottomrule
\end{tabular}
\end{center}

At $F$, $0<\zeta<1$ implies $p_{2,F}<2<q_{2,F}$, where $1/p_{2,F}=1-c_F$ and $1/q_{2,F}=d_F$. 
At this endpoint, the comparison between the spatial and temporal gains reduces to a lower bound on the order of the potential:
\begin{align*}
 \delta_{1,F}\ge\delta_{2,F}
 &\iff a_F+b_F\le c_F+d_F\\
 &\iff\frac{2\alpha-1/2}{n}\ge\frac12\\
 &\iff\alpha\ge\frac{n+1}{4}.
\end{align*}
For $n\ge3$ this follows from $\alpha>\frac{n-1}{2}$, and for $n=2$ it is the condition $\alpha\ge\frac34$ in \eqref{eq:S}. The formulas in the table also give $na_F<\frac{n+1}{2}-\alpha$ and $nb_F<\frac{n+1}{2}-\alpha$.
Thus Theorem \ref{thm:sufficiency_1} applies:
\begin{equation}\label{eq:Fendpoint}
 \norm{\widetilde{I}_\alpha f}_{L_x^{q_{1,F}}L_y^{q_{2,F}}}
 \le C_F\norm{f}_{L_x^{p_{1,F}}L_y^{p_{2,F}}}.
\end{equation}

At $E$, the same formulas give $na_E<\frac{n+1}{2}-\alpha$, $nb_E<\frac{n+1}{2}-\alpha$, $\delta_{2,E}=\alpha-\frac{n-1}{2}$, and
\begin{align*}
 \frac{n-1+2\alpha}{2n}=1-\frac{\eta E+(1-\eta)E}{n}=\delta_{1,E}\ge\delta_{2,E}=1-\zeta E-(1-\zeta)E=\alpha-\frac{n-1}{2}.
\end{align*}
All four coordinates are positive and less than one. Theorem \ref{thm:sufficiency_2} gives
\begin{equation}\label{eq:Eendpoint}
 \norm{\widetilde{I}_\alpha f}_{L_x^{q_{1,E}}L_y^{q_{2,E}}}
 \le C_E\norm{f}_{L_x^{p_{1,E}}L_y^{p_{2,E}}}.
\end{equation}

For every $1/2\le s\le\frac{n+1}{2}-\alpha$, the path stays in the admissible region:
\begin{align*}
 &\frac{n+1-2\alpha}{2n}>a(s)\ge\frac{\eta(n+1-2\alpha)}{2n}>0, \qquad \frac{n+1-2\alpha}{2n}>b(s)\ge\frac{(1-\eta)(n+1-2\alpha)}{2n}>0,\\
 \qquad
 &0<c(s),d(s)<s\le\frac{n+1}{2}-\alpha<1.
 \end{align*}
Furthermore, \[
\delta_1(s)\ge\delta_2(s)
 \iff n+1-2\alpha\le(n+1)s.\]
The last condition follows from
\begin{equation*}
 n+1-2\alpha\le\frac{n+1}{2}\le(n+1)s.
\end{equation*}
We also have $\delta_1(s)\ge\delta_{1,F}\ge1/2$ and $\delta_2(s)\ge\alpha-\frac{n-1}{2}>0$.

Let
\begin{equation*}\label{eq:theta}
\vartheta=\frac{1/2-\delta_2}{n/2-\alpha}\in(0,1).
\end{equation*}
Both inequalities follow from $0<1/2-\delta_2<n/2-\alpha$.
With this choice,
\begin{align*}
 1-\delta_2&=(1-\vartheta)F+\vartheta E
 =(1-\vartheta)\frac12+\vartheta\left(\frac{n+1}{2}-\alpha\right).
\end{align*}
Since the reciprocal exponents are affine along the path, we obtain
\begin{align*}
 \frac1{p_1}
 &=1-a=1-[(1-\vartheta)a_F+\vartheta a_E]\\
 &=(1-\vartheta)(1-a_F)+\vartheta(1-a_E)
 =\frac{1-\vartheta}{p_{1,F}}+\frac\vartheta{p_{1,E}},\\
 \frac1{p_2}
 &=1-c=(1-\vartheta)(1-c_F)+\vartheta(1-c_E)
 =\frac{1-\vartheta}{p_{2,F}}+\frac\vartheta{p_{2,E}},\\
 \frac1{q_1}
 &=b=(1-\vartheta)b_F+\vartheta b_E
 =\frac{1-\vartheta}{q_{1,F}}+\frac\vartheta{q_{1,E}},\\
 \frac1{q_2}
 &=d=(1-\vartheta)d_F+\vartheta d_E
 =\frac{1-\vartheta}{q_{2,F}}+\frac\vartheta{q_{2,E}}.
\end{align*}
We now apply the interpolation theorem of Benedek and Panzone \cite{BenedekPanzone} for mixed-norm spaces, in the form stated in \cite[Theorem 4.4]{MarinelliRockner}. Interpolating between the two bounds for $\widetilde{I}_\alpha$ in
\eqref{eq:Fendpoint} and \eqref{eq:Eendpoint} gives
\begin{equation*}\label{eq:finalbound}
\norm{\widetilde{I}_\alpha f}_{L_x^{q_1}L_y^{q_2}}
 \le C_F^{1-\vartheta}C_E^\vartheta\norm{f}_{L_x^{p_1}L_y^{p_2}}.
\end{equation*}

\subsection{Proof of necessity}

We show that the estimate
\begin{align*}
 \|\widetilde I_\alpha f\|_{L_x^{q_1}L_y^{q_2}}
 \lesssim\|f\|_{L_x^{p_1}L_y^{p_2}}
\end{align*}
implies every condition in \eqref{eq:N}. We test the estimate on cylinders and thin cones.

\medskip\noindent\textbf{Cylinder tests.}
For $\varrho,h>0$, let $Q_{\varrho,h}=B_\varrho (0)\times[0,h]$ and let
$f_{\varrho,h}=\mathbf 1_{Q_{\varrho,h}}$. Here $B_\varrho (0)$ denotes the ball in $\mathbb R^n$ of radius $\varrho$ centered at $0$, and $[0,h]$ is an interval in $\mathbb R$. Then
\begin{align}
 \|f_{\varrho,h}\|_{L_x^{p_1}L_y^{p_2}}
 &=\left(\int_{|x|<\varrho}
    \left(\int_0^h 1\,dy\right)^{p_1/p_2}dx\right)^{1/p_1}
 \approx \varrho^{n/p_1}h^{1/p_2}.
 \label{nec:cylinder-input}
\end{align}
If $0<y\le h$, the conditions $0\le y-t\le h$ and $t>|u|$
reduce to $|u|<t\le y$. Consequently,
\begin{align}
 \widetilde I_\alpha f_{\varrho,h}(x,y)
 &=\int_{B_\varrho (x)\cap B_y(0)}
       \int_{|u|}^{y}(t^2-|u|^2)^{\alpha-\frac{n+1}{2}}\,dt\,du.
       \label{nec:intersection}
\end{align}
First suppose that $h\le \varrho /2$, $|x|\le \varrho /2$, and $0<y\le h$. Then
$B_y(0)\subset B_\varrho (x)$. Integrating in $u$ first
and setting $u=tz$ gives
\begin{align*}
 \widetilde I_\alpha f_{\varrho,h}(x,y)
 &=\int_0^y\int_{|u|<t}(t^2-|u|^2)^{\alpha-\frac{n+1}{2}}\,du\,dt \notag\\
 &=\int_0^y t^{2\alpha-1}\,dt
   \int_{|z|<1}(1-|z|^2)^{\alpha-\frac{n+1}{2}}\,dz
 \approx c_{n,\alpha}y^{2\alpha}.
\end{align*}
Restriction to $Q_{\varrho /2,h}$ now yields
\begin{align*}
 \|\widetilde I_\alpha f_{\varrho,h}\|_{L_x^{q_1}L_y^{q_2}}
 &\gtrsim \varrho^{n/q_1}\left(\int_0^h y^{2\alpha q_2}\,dy\right)^{1/q_2}
 \asymp \varrho^{n/q_1}h^{2\alpha+1/q_2}.
\end{align*}
Comparison with \eqref{nec:cylinder-input} gives
\[
 \varrho^{-n\delta_1}h^{2\alpha-\delta_2}\lesssim1
 \qquad(0<h\le \varrho /2).
\]
Setting $h=\varrho /2$ and considering the limits of $\varrho$ at zero and at infinity
forces $n\delta_1+\delta_2=2\alpha$. Taking $h=1$ and letting
$\varrho \to\infty$ gives $\delta_1\ge0$, or $p_1\le q_1$.

For the time exponents, take $\varrho =1$, $h>2$, $|x|<1/2$, and $2<y<h$.
The fixed region $|u|<1/2$, $1<t<3/2$ contributes to
\eqref{nec:intersection}. Hence $\widetilde I_\alpha f_{1,h}(x,y)\gtrsim1$
uniformly on $B_{1/2}(0)\times(2,h)$. It follows that
\[
 (h-2)^{1/q_2}\lesssim
 \|\widetilde I_\alpha f_{1,h}\|_{L_x^{q_1}L_y^{q_2}}
 \lesssim h^{1/p_2}.
\]
Letting $h\to\infty$ proves $p_2\le q_2$, that is, $\delta_2\ge0$.

\medskip\noindent\textbf{The spatial output exponent.}
To obtain the strict bound on $q_1$, fix
$h>2\varrho$ and restrict the output to the strip
$|x|+\varrho <y<|x|+h-\varrho$. For each $u\in B_\varrho (x)$, set $r=|u|$. Then
$y-h\le |x|-\varrho \le r\le |x|+\varrho <y$. All $t\in(r,y)$ therefore contribute.
Since $-1<\alpha-(n+1)/2<0$,
\begin{align*}
 \int_r^y(t+r)^{\alpha-\frac{n+1}{2}}(t-r)^{{\alpha-\frac{n+1}{2}}}\,dt
 &\gtrsim (y+r)^{\alpha-\frac{n+1}{2}}(y-r)^{\alpha-\frac{n-1}{2}} \notag\\
 &\gtrsim (2|x|+h)^{\alpha-\frac{n+1}{2}}
        (y-|x|-\varrho )^{\alpha-\frac{n-1}{2}}.
\end{align*}
Integration over $B_\varrho (x)$ and then over the strip in $y$ gives
\begin{align*}
 \|\widetilde I_\alpha f_{\varrho,h}\|_{L_x^{q_1}L_y^{q_2}}
 &\gtrsim \varrho^n
    \left(\int_0^{h-2\varrho}v^{{\left(\alpha-\frac{n-1}{2}\right)}q_2}\,dv\right)^{1/q_2}
    \left(\int_{\mathbb R^n}(2|x|+h)^{{\left(\alpha-\frac{n+1}{2}\right)} q_1}\,dx\right)^{1/q_1}.
 \label{nec:strip}
\end{align*}
For fixed $\varrho,h$, the assumed estimate makes the left-hand side finite. In polar coordinates, the last integral
converges if and only if its tail converges. Thus we must have
\[\int_h^\infty r^{n-1+\left(\alpha-\frac{n+1}{2}\right)q_1 }\,dr<\infty \qquad \iff\qquad \frac{n}{q_1}<\frac{n+1-2\alpha}{2}.\] 

\medskip\noindent\textbf{The spatial input exponent.}
Consider the truncated cone
\[
 W_{\varrho,h}=\{(u,t):\,0\le t-|u|\le h,\quad t+|u|\le \varrho \}.
\]
At radius $r=|u|$, the time slice has length $\min\{h,(\varrho -2r)_+\}$.
This length is at most $\min\{\varrho,h\}$, vanishes for $r\ge \varrho /2$, and
is at least $\tfrac12\min\{\varrho,h\}$ for $r\le \varrho /4$. Hence
\[
 \|\mathbf1_{W_{\varrho,h}}\|_{L_x^{p_1}L_y^{p_2}}
 \approx \varrho^{n/p_1}\min\{\varrho,h\}^{1/p_2}.
\]
Reflect the set across the time-zero hyperplane, writing $W^-_{\varrho,h}=\{(u,-t):(u,t)\in W_{\varrho,h}\}$.
This places the kernel variables in the forward cone for output points near the origin. Take $\varrho \ge8h$
and restrict the input to $\varrho /8<r<\varrho /4$, $t=-r-s$, $h/2<s<h$.
This subset lies in $W^-_{\varrho,h}$ since $2r+s\le \varrho$. For
$|x|<h/8$, $0<y<h/8$, the triangle inequality gives
\begin{align*}
 y-t-|x-u|&=y+s+r-|x-u|\approx h,\qquad
 y-t+|x-u|\approx \varrho .
\end{align*}
Both factors are positive. The chosen subset has measure comparable to
$\varrho^n h$, so its contribution is bounded below by $\varrho^n h(\varrho h)^{\alpha-{(n+1)}/{2}}$.
Taking the output norm on $B_{h/8}(0)\times(0,h/8)$ gives
\begin{align}
 \varrho^{\alpha+(n-1)/2}h^{\alpha-(n-1)/2+n/q_1+1/q_2}
 &\lesssim \varrho^{n/p_1}h^{1/p_2}.
\end{align}
Fixing $h=1$ and letting $\varrho \to\infty$ gives $ {2n}/{p_1'}\le{n+1-2\alpha}$.

To exclude equality, weight the same cone at all radii between $4$ and $R$:
\[
 f_R(u,t)=|u|^{-n/p_1}\,
   \mathbf1_{\{4<|u|<R\}}\,
   \mathbf1_{\{1/2<-t-|u|<1\}},\qquad R>4.
\]
The time slices have length $1/2$, and hence
\[\|f_R\|_{L_x^{p_1}L_y^{p_2}}\approx(\log(R/4))^{1/p_1}.\]
For $(x,y)\in B_{1/8}(0)\times(0,1/8)$, the two factors above are comparable to
$1$ and $r$, respectively. Thus
\[
 \widetilde I_\alpha f_R(x,y)
 \gtrsim\int_4^R r^{\alpha-(n+1)/2-1+n-n/p_1}\,dr.
\]
If $ {2n}/{p_1'}={n+1-2\alpha}$, this lower bound is $\log(R/4)$ on a fixed set
whose indicator has positive mixed norm. This contradicts the assumed estimate as
$R\to\infty$, since $p_1>1$. We conclude that \[
 \frac{n}{p_1'}<\frac{n+1-2\alpha}{2}.
\]

\medskip\noindent\textbf{Comparison of the two gains: opposite angular caps.}
Fix $0<\varepsilon<1/4$, a unit vector $e\in\mathbb R^n$, and
$R=\varepsilon^{-1/2}$, so that $R^2\varepsilon^2=\varepsilon$.
Define the output set and the region of integration, respectively, by
\begin{align*}
 E_\varepsilon
 &=\left\{(x,y):
   \begin{aligned}
    &R<|x|<2R,\quad \angle(x,e)<\varepsilon/2, \quad y<0,\quad 0<y^2-|x|^2<\varepsilon
   \end{aligned}\right\},\\
 K'_\varepsilon
 &=\left\{(u,t):
   \begin{aligned}
    &R<|u|<2R,\quad \angle(-u,e)<\varepsilon/2, \quad t>0,\quad \varepsilon/2<t^2-|u|^2<\varepsilon
   \end{aligned}\right\},
\end{align*}
where $\angle(x,e)$ denotes the angle between $x$ and $e$. For the input, take $f_\varepsilon=\mathbf1_{K_\varepsilon}$, where
\[
 K_\varepsilon=\left\{(z,w):
   \begin{aligned}
    &R<|z|<4R,\quad \angle(z,e)<\varepsilon/2, \quad w<0,\quad 0<w^2-|z|^2<16\varepsilon
   \end{aligned}\right\}.
\]

We claim that $E_\varepsilon-K'_\varepsilon\subset K_\varepsilon$.
Indeed, write $r=|x|$, $s=|u|$, $y=-r-\eta$, $t=s+\xi$.
Rationalizing the time increments gives
\[
 0<\eta=\frac{y^2-r^2}{|y|+r}\le\frac{\varepsilon}{2R},
 \qquad
 0<\xi=\frac{t^2-s^2}{t+s}\le\frac{\varepsilon}{2R}.
\]
Let $\theta=\angle(x,-u)$. Since both $x$ and $-u$ make an angle
less than $\varepsilon/2$ with $e$, we have $\theta<\varepsilon$.
The law of cosines gives
\begin{align*}
 |x-u|^2&=(r+s)^2-2rs(1-\cos\theta),\\
 H=(y-t)^2-|x-u|^2
 &=2rs(1-\cos\theta)+2(r+s)(\eta+\xi)+(\eta+\xi)^2.
\end{align*}
Each term in $H$ is nonnegative and the middle term is positive. Since $1-\cos\theta\le\theta^2/2$,
\[
 0<H\le 4R^2\varepsilon^2+8\varepsilon+(\varepsilon/R)^2
 <16\varepsilon.
\]
Moreover, $x\cdot e>r\cos(\varepsilon/2)$ and $(-u)\cdot e>s\cos(\varepsilon/2)$, so
\[
 (x-u)\cdot e>(r+s)\cos(\varepsilon/2)
 \ge |x-u|\cos(\varepsilon/2).
\]
Thus $\angle(x-u,e)<\varepsilon/2$. We also have $y-t<0$ and
$R<2R\cos(\varepsilon/2)<|x-u|\le r+s<4R$. This proves the inclusion.

In polar coordinates, the volume of the spatial projection of
$E_\varepsilon$ is
\[
 \int_R^{2R} r^{n-1}\,dr
 \int_{\{\omega\in\mathbb S^{n-1}:\,\angle(\omega,e)<\varepsilon/2\}}
       d\omega
 \approx R^n\varepsilon^{n-1}=\varepsilon^{(n-2)/2}.
\]
Reflection gives the same volume for the spatial projection of $K'_\varepsilon$.
The wider radial interval in $K_\varepsilon$ changes this estimate only by
a constant. For fixed spatial radius $r\approx R$, each time slice of
$E_\varepsilon$, $K'_\varepsilon$, or $K_\varepsilon$ has length comparable
to $\varepsilon/R$. Indeed, for fixed $0\le c_1<c_2$,
\[
 \sqrt{r^2+c_2\varepsilon}-\sqrt{r^2+c_1\varepsilon}
 =\frac{(c_2-c_1)\varepsilon}
        {\sqrt{r^2+c_2\varepsilon}+\sqrt{r^2+c_1\varepsilon}}
 \approx\varepsilon^{3/2}.
\]
In particular,
$|K'_\varepsilon|\asymp\varepsilon^{(n-2)/2+3/2}
=\varepsilon^{(n+1)/2}$. On this set
$(t^2-|u|^2)^{\alpha-\frac{n+1}{2}}\approx\varepsilon^{\alpha-\frac{n+1}{2}}$. Hence, for $(x,y)\in E_\varepsilon$,
\begin{align*}
 \widetilde I_\alpha f_\varepsilon(x,y)
 &\ge\int_{K'_\varepsilon}(t^2-|u|^2)^{\alpha-\frac{n+1}{2}}
                  \mathbf1_{K_\varepsilon}(x-u,y-t)\,du\,dt\\
 &\gtrsim\varepsilon^{\alpha-\frac{n+1}{2}}|K'_\varepsilon|
 \approx\varepsilon^\alpha.
\end{align*}

Taking the $y$-norm first and the $x$-norm second therefore gives
\begin{align*}
 \|\widetilde I_\alpha f_\varepsilon\|_{L_x^{q_1}L_y^{q_2}}
 &\gtrsim\varepsilon^{\alpha+(n-2)/(2q_1)+3/(2q_2)},\\
 \|f_\varepsilon\|_{L_x^{p_1}L_y^{p_2}}
 &\approx\varepsilon^{(n-2)/(2p_1)+3/(2p_2)}.
\end{align*}
The assumed estimate bounds the ratio of the output norm to the input norm uniformly as
$\varepsilon\downarrow0$. Using the scaling identity established above,
we obtain $\varepsilon^{\delta_1-\delta_2}\lesssim1$ for every sufficiently
small $\varepsilon$, which forces $\delta_2\le\delta_1$.

\section*{Acknowledgment}

OpenAI's ChatGPT was used to generate the original proof of sufficiency in Theorem~\ref{thm:main} and to revise the language of the manuscript. Anthropic's Claude was used to review the manuscript and to draft the present introduction. It also generated the proof of Theorem~\ref{prd mix no wgh}, the proof of sufficiency and the operator norm formula \eqref{eq:sharpangle} in Theorem~\ref{main thm rtt in 2}, the extension of Theorem~\ref{thm:sufficiency_1} to the range $\frac12\le\alpha<\frac{n+1}2$, and, in Section~6, the treatment of the kernels $\mathcal G_w$ and the proofs of Lemmas~\ref{lem:Laplace} and~\ref{lem:est_K_1}. The authors take responsibility for the mathematical content and the final text.


\begin{thebibliography}{99}

% --- entries added with the new introduction ---
\bibitem{Bak}
J.-G. Bak, \emph{Sharp estimates for the Bochner--Riesz operator of negative order in $\mathbf R^2$}, Proc. Amer. Math. Soc. \textbf{125} (1997), no.~7, 1977--1986.

\bibitem{BeceanuGoldberg}
M. Beceanu and M. Goldberg, \emph{Strichartz estimates and maximal operators for the wave equation in $\mathbb R^3$}, J. Funct. Anal. \textbf{266} (2014), no.~3, 1476--1510.

\bibitem{BenedekPanzone}
A. Benedek and R. Panzone, \emph{The space $L^p$, with mixed norm}, Duke Math. J. \textbf{28} (1961), no.~3, 301--324.

\bibitem{Borjeson1986}
L. B\"orjeson, \emph{Estimates for the Bochner--Riesz operator with negative index}, Indiana Univ. Math. J. \textbf{35} (1986), no.~2, 225--233.

\bibitem{Borjeson1988}
L. B\"orjeson, \emph{Mixed norm estimates for certain means}, Trans. Amer. Math. Soc. \textbf{309} (1988), no.~2, 517--541.

\bibitem{ChoKimLeeShim2005}
Y. Cho, Y. Kim, S. Lee, and Y. Shim, \emph{Sharp $L^p$--$L^q$ estimates for Bochner--Riesz operators of negative index in $\mathbb R^n$, $n\ge3$}, J. Funct. Anal. \textbf{218} (2005), no.~1, 150--167.

\bibitem{DLMF}
\emph{NIST Digital Library of Mathematical Functions}, F.~W.~J. Olver et al., eds., \url{https://dlmf.nist.gov/}.

\bibitem{Foschi}
D. Foschi, \emph{Inhomogeneous Strichartz estimates}, J. Hyperbolic Differ. Equ. \textbf{2} (2005), no.~1, 1--24.

\bibitem{GinibreVelo}
J. Ginibre and G. Velo, \emph{Generalized Strichartz inequalities for the wave equation}, J. Funct. Anal. \textbf{133} (1995), no.~1, 50--68.

\bibitem{Gutierrez2000}
S. Guti\'errez, \emph{A note on restricted weak-type estimates for Bochner--Riesz operators with negative index in $\mathbb R^n$, $n\ge2$}, Proc. Amer. Math. Soc. \textbf{128} (2000), no.~2, 495--501.

\bibitem{Gutierrez2004}
S. Guti\'errez, \emph{Non trivial $L^q$ solutions to the Ginzburg--Landau equation}, Math. Ann. \textbf{328} (2004), no.~1--2, 1--25.

\bibitem{HardyLittlewood}
G.~H. Hardy and J.~E. Littlewood, \emph{Some properties of fractional integrals. I}, Math. Z. \textbf{27} (1928), 565--606.

\bibitem{Harmse}
J. Harmse, \emph{On Lebesgue space estimates for the wave equation}, Indiana Univ. Math. J. \textbf{39} (1990), no.~1, 229--248.

\bibitem{Hormander}
L. H\"ormander, \emph{Estimates for translation invariant operators in $L^p$ spaces}, Acta Math. \textbf{104} (1960), 93--140.

\bibitem{KeelTao}
M. Keel and T. Tao, \emph{Endpoint Strichartz estimates}, Amer. J. Math. \textbf{120} (1998), no.~5, 955--980.

\bibitem{KenigRuizSogge}
C.~E. Kenig, A. Ruiz, and C.~D. Sogge, \emph{Uniform Sobolev inequalities and unique continuation for second order constant coefficient differential operators}, Duke Math. J. \textbf{55} (1987), no.~2, 329--347.

\bibitem{KwonLee}
Y. Kwon and S. Lee, \emph{Sharp resolvent estimates outside of the uniform boundedness range}, Comm. Math. Phys. \textbf{374} (2020), no.~3, 1417--1467.

\bibitem{Lee2003}
S. Lee, \emph{Some sharp bounds for the cone multiplier of negative order in $\mathbb R^3$}, Bull. London Math. Soc. \textbf{35} (2003), no.~3, 373--390.

\bibitem{Riesz1949}
M. Riesz, \emph{L'int\'egrale de Riemann--Liouville et le probl\`eme de Cauchy}, Acta Math. \textbf{81} (1949), 1--222.

\bibitem{Strichartz1977}
R.~S. Strichartz, \emph{Restrictions of Fourier transforms to quadratic surfaces and decay of solutions of wave equations}, Duke Math. J. \textbf{44} (1977), no.~3, 705--714.

\bibitem{Taggart}
R.~J. Taggart, \emph{Inhomogeneous Strichartz estimates}, Forum Math. \textbf{22} (2010), no.~5, 825--853.

\bibitem{Wang}
Z. Wang, \emph{Fractional integration with singularity on the light-cone}, preprint, arXiv:2611.20032 (2026).

% --- original entries ---


\bibitem{DAdBa}
D. Adams and R. Bagby, \emph{Translation-dilation invariant estimates for Riesz
potentials}, Indiana Univ. Math. J. \textbf{23} (1973/74), 1051--1067.

\bibitem{TCheSn}
T. Chen and W. Sun, \emph{Hardy--Littlewood--Sobolev inequality on mixed-norm
Lebesgue spaces}, J. Geom. Anal. \textbf{32} (2022), no.~3, Paper No.~101, 43~pp.



\bibitem{ChoKimLeeShim}
Y. Cho, Y. Kim, S. Lee, and Y. Shim,
$L^p$--$L^q$ estimates for convolutions with distribution kernels
having singularities on the light cone,
\emph{Hokkaido University Preprint Series in Mathematics},
no.~684 (2005), 1--17.


\bibitem{MarinelliRockner}
C.~Marinelli and M.~R\"ockner, \emph{On the maximal inequalities of
Burkholder, Davis and Gundy}, Expo. Math. \textbf{34} (2016), no.~1, 1--26. Theorem~4.4 is cited from the preprint version (2013), p.~12,
\url{https://bibos.math.uni-bielefeld.de/preprints/13-08-451.pdf}.


\bibitem{Oberlin1989}
D.~M. Oberlin,
Convolution estimates for some distributions with singularities
on the light cone,
\emph{Duke Math. J.} \textbf{59} (1989), no.~3, 747--757.




\bibitem{Ournycheva}
E.~Ournycheva, \emph{$(L^p,L^q)$ estimates of potentials with oscillating
kernel}, arXiv:math/0207095 (2002), Theorem~2.1~I(3).
\url{https://arxiv.org/abs/math/0207095}.






\bibitem{SaWa}
E. Sawyer and Z. Wang, \emph{The product Stein--Weiss theorem},
Studia Math. \textbf{256} (2021), no.~3, 259--309.



\bibitem{ShXY} 
Z. Shuang, J. Xiao and C. Yue, Hyperbolic Riesz potentials-capacities. \emph{in progress}.

% \bibitem{Colliander}
% J.~Colliander, \emph{Nonlinear Schr\"odinger equations}, course notes,
% Theorem~1.25 (Hardy--Littlewood--Sobolev fractional integration).
% \url{https://www.math.toronto.edu/colliand/NLSCourse/nls_course.pdf}.
\end{thebibliography}
\end{document}